\RequirePackage{fix-cm}
\documentclass{svjour3}                     %
\smartqed  %

\usepackage{tabularx}
\usepackage{amsmath}
\usepackage{amssymb}
\usepackage{dsfont}
\usepackage{rotating}
\usepackage{multirow}
\usepackage{epstopdf}
\usepackage{newtxmath}
\usepackage{mathtools}

\usepackage{multirow} %
\usepackage{longtable,tabu} %
\usepackage{hhline}
\usepackage[linesnumbered,ruled,vlined]{algorithm2e}

\usepackage{tikz}
\usetikzlibrary{math}
\usetikzlibrary{arrows.meta}
\usetikzlibrary{patterns}
\usepackage{pgfplots}
\usepackage{siunitx}
\usepackage{nicefrac}

\usepackage{graphicx}
\graphicspath{{figures/}}

\usepackage{bm}
\usepackage{booktabs}
\usepackage{xcolor}
\usepackage{enumitem}
\usepackage[colorlinks=true,linkcolor=blue!50!black,citecolor=blue!50!black,urlcolor=blue!50!black]{hyperref}

\usepackage{hyperref}
\hypersetup{
	colorlinks=true,
	linkcolor=black, %
	citecolor=black, %
	urlcolor=blue  } %
\usepackage{todonotes}

\newcommand{\R}{\mathbb{R}}
\newcommand{\Rtwo}{\mathbb{R}^2}
\newcommand{\Ogrande}{\mathcal{O}}

\renewcommand{\L}{\mathrm{L}}

\newcommand{\CFL}{\ensuremath{\text{CFL}}}
\newcommand{\SCOUT}{\ensuremath{\text{SCOUT}}}
\newcommand{\SL}{\ensuremath{\text{SL}}}

\newcommand{\dd}{\mathrm{\Delta}}
\newcommand{\dt}{\mathrm{\Delta}t}
\newcommand{\ds}{\mathrm{\Delta}s}
\newcommand{\dx}{\mathrm{\Delta}x}
\newcommand{\dy}{\mathrm{\Delta}y}
\newcommand{\tn}{\ensuremath{t^n}}
\newcommand{\tnn}{\ensuremath{t^{n+1}}}

\newcommand{\ipm}{\ensuremath{i+1/2}}
\newcommand{\imm}{\ensuremath{i-1/2}}

\newcommand{\jpm}{\ensuremath{j+1/2}}
\newcommand{\jmm}{\ensuremath{j-1/2}}
\renewcommand{\vec}[1]{\bm{#1}}
\newcommand{\x}{\vec{x}}
\newcommand{\y}{\vec{y}}
\renewcommand{\t}{\vec{t}}
\renewcommand{\u}{\vec{u}}
\newcommand{\F}{\vec{F}}
\newcommand{\n}{\vec{n}}

\newcommand{\X}{\vec{X}}
\newcommand{\Hflux}{H_f}
\newcommand{\Htflux}{\tilde{H}_f}
\newcommand{\Hdiff}{H_f^{\text{diff}}}
\newcommand{\pder}[2]{{\partial_{#1}#2}}

\newcommand{\intd}{\ensuremath{\mathrm{d}}}    %
\newcommand{\ddiv}[1]{\nabla \cdot #1}
\newcommand{\ggrad}[1]{\nabla #1}

\newcommand{\ddivxt}[1]{\nabla_{\vec{x},t} \cdot #1}
\newcommand{\ggradxt}[1]{\nabla_{\vec{x},t} #1}
\newcommand{\domainlag}{\omega_L}
\newcommand{\rec}{\ensuremath{\mathcal{R}}}
\newcommand{\gradop}{\ensuremath{\mathcal{G}}}
\newcommand{\divop}{\ensuremath{\mathcal{D}}}
\newcommand{\domain}{\Omega}
\newcommand{\cell}{\omega}
\newcommand{\cellc}{\omega_c}
\newcommand{\cellpc}{\omega_{pc}}
\newcommand{\cellcarea}{|\omega_c|}
\newcommand{\cellcfaces}{\mathcal{F}(c)}
\newcommand{\facenormalc}{\n_{cf}}

\newcommand{\qavgc}{\bar{q}_c}
\newcommand{\Qavg}{\bar{Q}}

\newcommand{\recoperator}{\rec\left[\Qavg^n\right]}
\newcommand{\recoperatorc}{\rec_c\left[\Qavg^n\right]}

\newcommand{\gradvertoperatorp}{\gradop_p\left[\Qavg^n\right]}

\newcommand{\divcelloperatorc}{\divop_c\left[\Qavg^n\right]}
\newcommand{\cdiff}{\ensuremath{\mu}}

\newfont{\numerikEleven}{ecrm1000}
\newfont{\numerikTen}{cmss10}
\newfont{\numerikNine}{cmss9}
\newfont{\numerikEight}{cmss8}

\definecolor{cA}{RGB}{204,224,245}
\tikzset{
	grid/.style={draw=black!40,line width=0.4pt},
	bottom/.style={fill=cA,fill opacity=0.9},
	side/.style={fill=black!10,fill opacity=0.5},
	facet/.style={fill=green!25,fill opacity=0.45},
	charS/.style={fill=orange!45,fill opacity=0.55},
	charSlab/.style={font=\large},
	edgeS/.style={draw=orange!60!black,line width=0.5pt},
	charl/.style={draw=red!70!black,line width=0.9pt},
	foot/.style={draw=blue!70!black,line width=1.4pt},
	face/.style={draw=green!50!black,line width=1.4pt},
}

\begin{document}
	
	\title{SCOUT beyond the line: Semi-Lagrangian COnservative and Unconditionally sTable schemes for nonlinear advection-diffusion problems on two-dimensional domains}

	\titlerunning{SCOUT 2D}        %
	
	\author{Silvia Preda}

	\institute{S. Preda \at Université de Bordeaux \\ \email{silvia.preda@u-bordeaux.fr} 
	}
	
	\date{Submitted: December 11, 2026}

	\maketitle
	
	\begin{abstract}
		
	Conservative semi-Lagrangian schemes combine the large time steps allowed by the characteristic based treatment of transport with the conservation properties of finite volume methods. Retaining both features beyond one space dimension and for nonlinear problems is, however, far from being straightforward. In this work, we build on the SCOUT approach to devise a genuinely two-dimensional semi-Lagrangian finite volume scheme for nonlinear advection-diffusion problems that is conservative by construction and free of any CFL stability restriction. The governing equations are integrated over space-time control volumes bounded by the true characteristics issued from each cell face, so that the departure regions become curved polygons and the control volumes become three-dimensional objects in space and time. Gauss theorem then turns the numerical flux into two contributions: the integral of the solution over the region swept by the face, which is computed exactly by polygon clipping on the computational Cartesian mesh, and a flux across the characteristic surface, which vanishes for linear transport and is evaluated with a Simpson rule along a parabolic foot edge in the nonlinear case. No dimensional splitting is involved. Diffusion is incorporated through a characteristic-based Crank-Nicolson discretization with vertex-based gradient operators, which leads to a symmetric positive definite system solved by a matrix-free conjugate gradient method. A wide set of benchmarks, ranging from rigid body rotation and swirling deformation flows to inviscid and viscous Burgers equations with curved shocks, demonstrates second order of accuracy, strict conservation and robustness with time steps well beyond the stability limit exhibited by explicit methods.

		\subclass{MSC 65 \and MSC 68}
	\end{abstract}

	\section{Introduction} \label{sec:intro}

Advection and diffusion processes are at the core of the mathematical description of how physical quantities such as heat, pollutants, or nutrients are carried and spread by a fluid, accounting for both the large-scale transport due to the flow (advection) and the smoothing effect of molecular mixing (diffusion). Indeed, advection-diffusion equations are of great relevance in many fields of science and engineering, with applications ranging from geophysical flows in oceans, rivers, and lakes, to aerospace and mechanical engineering, atmospheric modeling for weather and climate prediction, and blood flow in the human cardiovascular system. In most of these applications the flow is genuinely multidimensional, hence the development of accurate, robust and efficient numerical methods for advection-diffusion problems in several space dimensions is still an active and challenging area of research.

Semi-Lagrangian ($\SL$) methods have gained increasing popularity thanks to their favorable resolution and stability properties with respect to classical upwind finite difference and finite volume schemes. In the $\SL$ framework, the advective term is rewritten along the trajectories of the flow and then discretized. Specifically, $\SL$ schemes trace the characteristic curves backward in time to locate the foot of the characteristic, where the numerical solution is recovered by means of interpolation or reconstruction techniques. First developed in the context of numerical weather prediction \cite{SL_29,SL_30}, these methods have since been successfully applied in a wide variety of fields, including environmental engineering for the simulation of free-surface flows in rivers and oceans \cite{SL_39,SL_40,ADERFSE}, plasma physics \cite{Vlasov2003,Vlasov2010,respaud2011,liu2025asymptotic}, kinetic theory \cite{Carrillo2007,SLBoltz12,SLkinI_Bos2021,boscarino2024conservative}, image processing \cite{Carlini2013,preda2025surface}, particle tracking in biology \cite{shotr2024}, and the numerical solution of Hamilton-Jacobi equations \cite{Falcone2002,carlini2025cweno}.

Semi-Lagrangian techniques have been extensively employed within finite difference schemes for environmental applications \cite{Casulli1990,Casulli1999}, as well as within finite volume formulations to achieve high order accuracy in the reconstruction step \cite{BoscheriDumbser,ader_fse}. A semi-Lagrangian approach for the simulation of solute transport and sorption processes in porous media is presented in \cite{ELLAM2006}, while $\SL$ algorithms on staggered meshes have been investigated in \cite{Bonaventura2000,rosatti2005semi}. Additionally, discontinuous Galerkin (DG) methods relying on a $\SL$ discretization of the advective terms were proposed in \cite{TumoloBonaventuraRestelli,TumoloBonaventura}. More recently, the semi-Lagrangian strategy has been adopted for the incompressible Navier-Stokes equations in vorticity-stream function formulation \cite{bonaventura2018vortexstream}, where a semi-implicit time discretization yields unconditional stability with respect to both advection and diffusion. Parabolic problems have been addressed in \cite{bonaventura2014siam,bonaventura2021advdiff} by semi-Lagrangian schemes in which the diffusive effects are taken into account at the foot of the characteristic through a Brownian motion approach.

One of the main advantages of the semi-Lagrangian approach is the possibility of adopting large time steps that are not limited by a Courant-Friedrichs-Lewy ($\CFL$) stability condition, which makes $\SL$ schemes an attractive alternative to explicit upwind discretizations. This feature has driven their rapid development in the last decade, especially for incompressible flows and linear transport problems or, more generally, for models in which exact conservation is not a strict requirement. In fact, standard $\SL$ methods have the fundamental drawback of not being conservative. Therefore, extending them to nonlinear advection problems that develop shock waves is far from trivial, since conservation must be guaranteed at the discrete level to obtain physically correct solutions. Conservative semi-Lagrangian formulations have been proposed to address this issue, see for instance \cite{QuiShu2011,LentineEtAl2011,EulLagWENO2012,ConsSL2021,bergami2023}. In \cite{QuiShu2011}, the numerical solution is integrated over a space-time control volume which is constructed for each grid point through a backward trajectory driven by a linearized characteristic velocity. Alternatively, conservation can be achieved by transporting the whole control volume backward in time and then integrating the advected quantity over the departure region, as done in \cite{SL_Lipscomb_2005,Lauritzen2010CSLAM,bergami2023}. %
A related family is given by Eulerian-Lagrangian methods, in which the space-time region is partitioned by approximate characteristics and the resulting equations are integrated with Runge-Kutta schemes, both in the DG \cite{CaiQiuYang2021} and in the finite volume framework, the latter recently extended to Burgers equation with shocks \cite{ChenNakaoQiuYang2025}. %
A conservative first order finite volume scheme with a semi-Lagrangian treatment of the advection terms, in which diffusion is neglected, was introduced in \cite{SL_Lin_1996}. Godunov-type methods able to run with arbitrarily large time steps were analyzed in terms of accuracy and stability in \cite{SL_Morton_1998} for general scalar conservation laws, whereas in \cite{SL_Leonard_1996} conservative and non-conservative advection formulations were combined to reduce the errors due to operator splitting. We also mention flux-based characteristic methods \cite{SL_Frlkovic_2002}, since they couple the conservation properties of finite volume schemes with the large time steps allowed by semi-Lagrangian advection.

The construction of conservative $\SL$ schemes becomes significantly more complex in multiple space dimensions. Indeed, the departure region associated with a computational cell is no longer an interval, but a deformed polygon with curved edges whose geometry must be approximated and over which the solution must be integrated, while the space-time control volume becomes a three-dimensional object. For this reason, several multidimensional $\SL$ methods resort to dimensional splitting, as in the flux-form schemes for tracer transport in atmospheric models \cite{SL_Lin_1996,SL_Leonard_1996,SWIFT2024} or in the two-dimensional extension of \cite{ChenNakaoQiuYang2025}, thus introducing splitting errors. Genuinely multidimensional strategies have mostly been developed for linear transport problems, such as the conservative $\SL$ DG methods without operator splitting \cite{CaiGuoQiu2017}, recently extended to curvilinear unstructured meshes \cite{CaiChenFuPan2025}, the conservative multidimensional $\SL$ finite difference schemes of \cite{XiongRussoQiu2019}, and the fourth-order $\SL$ finite volume WENO scheme without operator splitting of \cite{ZhengCaiQiuQiu2022}. %
Other recent contributions include the non-splitting Eulerian-Lagrangian finite volume WENO schemes for two-dimensional nonlinear convection-diffusion equations \cite{ELWENO2D2025}, the fourth- and higher-order semi-Lagrangian finite volume methods for the two-dimensional advection equation on complex domains \cite{SLFV2D2025}, the conservative cascade $\SL$ method for the Vlasov equation \cite{CCSL2025}, and the machine learning-assisted conservative $\SL$ schemes of \cite{ChenGuoZhong2023,ChenGuoZhong2025}, in which the tracking of the upstream cells is learned from data. Nevertheless, genuinely multidimensional conservative $\SL$ schemes for nonlinear advection-diffusion problems at large $\CFL$ numbers remain scarce.

In \cite{SLIMEX}, a conservative $\SL$ method inspired by \cite{QuiShu2011} was combined with an implicit-explicit time integrator and tested on the nonlinear advection-diffusion equation and on the one-dimensional shallow water equations. The space-time control volume is built upon the backward trajectory of a pseudo-characteristic for each grid point, so that, by Gauss theorem, the flux across the corresponding space-time surface vanishes. Although this formulation is in principle unconditionally stable, the maximum $\CFL$ number used for the benchmarks in \cite{QuiShu2011,SLIMEX} was $\CFL=3$, and $\CFL=2.6$ for the nonlinear Burgers equation in \cite{ConsSL2021}. In our previous work \cite{scout1d2026}, we instead introduced the SCOUT schemes, in which the space-time control volumes are defined by the real backward characteristics, and the integral across the space-time surface of the characteristic, which does not vanish in general for nonlinear problems, is explicitly computed. The foot of the characteristic is then given by the solution of a nonlinear equation, which is not required for linear problems, leading to conservative and unconditionally stable finite difference schemes that were run with $\CFL$ numbers up to $100$. Furthermore, the diffusion terms were discretized by a characteristic-based Crank-Nicolson scheme on the space-time control volume, differently from the diffusive displacement of \cite{bonaventura2014siam} and from the stochastic streamlines of \cite{bonaventura2021advdiff}.

In this work, we extend the SCOUT approach to two space dimensions and recast it as a finite volume scheme on uniform Cartesian meshes. The governing equations are integrated over space-time control volumes obtained by tracing backward in time the characteristics that originate from the boundary of each computational cell. From the mathematical point of view, the terms involved in the computation of the numerical fluxes are similar to those of the one-dimensional case. However, their evaluation is considerably more demanding, since the space-time surfaces swept by the characteristics are now two-dimensional manifolds embedded in a three-dimensional space, and the corresponding departure regions at the old time level are, in general, curved polygons.
For each cell face, the characteristics emanating from its two vertices and from its midpoint are traced back in time: in the nonlinear case, the foot of each characteristic is obtained by solving a scalar equation for the transported value with a safeguarded Newton method, while in the linear case it is given by a third-order Taylor expansion of the trajectory. The three feet define a parabolic foot edge which bounds the region swept by the face at the old time level, and the piecewise linear reconstruction of the solution is integrated exactly over this region by intersecting it with the computational mesh through polygon clipping. The integral over the characteristic surface, which only involves the flux seen by an observer moving with the characteristic speed, is computed with the Simpson rule on the same three characteristics, thus ensuring that the swept region and the characteristic surface share the same foot edge. The contributions of the surfaces traced by the cell vertices cancel in the update of each cell, so that the scheme is conservative by construction. The diffusion terms are discretized by a two-dimensional characteristic-based Crank-Nicolson method, in which the explicit diffusive flux is evaluated along the foot edge, while the implicit part relies on vertex-based gradient and divergence operators, leading to a symmetric positive definite linear system that is solved with a matrix-free conjugate gradient method. Dirichlet boundary conditions are imposed by prescribing the boundary state in an extended domain, so that no boundary values at intermediate times are required. The resulting scheme is second order accurate for smooth solutions, and it is run in the numerical tests with $\CFL$ numbers up to $\CFL=10$.
As a result, we obtain a conservative and unconditionally stable semi-Lagrangian finite volume scheme for nonlinear advection-diffusion problems in two space dimensions.

The paper is organized as follows. Section~\ref{sec:advection} introduces the two-dimensional advection equation and details the $\SCOUT$ method for both linear and nonlinear cases. In Section~\ref{sec:numApprox}, we account for the numerical approximation of the semi-discrete finite volume-type scheme. Section~\ref{sec:advdiff} is devoted to present the discretization of the diffusion terms which are incorporated in the $\SCOUT$ approach. Finally, Section~\ref{sec:numTests} validates our scheme against a broad set of two-dimensional tests covering linear and nonlinear advection, as well as advection-diffusion scenarios. Conclusions and directions for future research are provided in Section~\ref{sec:concl}.

	\section{Advection} \label{sec:advection}
	
	Along the lines of \cite{scout1d2026}, we start by considering the two-dimensional advection equation of a scalar quantity $q=q(\x,t)$ over a velocity field $\u=\u(\x,t)$ in its conservative form:
	\begin{equation}\label{eq:adv2d}
		\begin{cases}
			\pder{t}{q} + \ddiv (\u q) = 0, & \text{for } \x,t \in \Rtwo \times (0,T],\\
			q(\x,0) = q_0(\x), & \text{for } \x \in \Rtwo,
		\end{cases}
	\end{equation}
	where $t\in\R^+_0$ is the time, bounded in the interval $(0,T]$, and $\x=(x,y)\in\Rtwo$ denotes the spatial coordinate. The flux and velocity fields can also be expanded on each spatial direction as $\F=(F,G)$ and $\u=(u,v)$, respectively. The model problem \eqref{eq:adv2d} is linear and, since the velocity $\u$ is prescribed, its solution can be easily determined by solving the system of characteristics
	\begin{equation}\label{eq:odeCharLinear}
		\frac{\intd \y}{\intd s} = -\u(\y,t-s), \quad s \in (0,t], \quad \y(0) = \x.
	\end{equation}
	The solution $q$ is constant along these trajectories and can be computed as $q(\x,t)=q_0(\y(t))$, with $\y(s)$ given by \eqref{eq:odeCharLinear}.

	More in general, we are interested in nonlinear hyperbolic conservation laws of the form
	\begin{equation}\label{eq:conslaw2d}
		\begin{cases}
			\pder{t}{q} + \ddiv \F(q(\x,t)) = 0, & \text{for } \x,t \in \Rtwo \times (0,T],\\
			q(\x,0) = q_0(\x), & \text{for } \x \in \Rtwo,
		\end{cases}
	\end{equation}
	where the flux function $\F$ now depends on the solution $q$ itself, and for which the system of characteristics becomes
	\begin{equation}\label{eq:odeCharF}
		\frac{\intd \y}{\intd s} = -\F'(q(\y,t-s)), \quad s \in (0,t], \quad \y(0) = \x,
	\end{equation}
	with $\F'=\ggrad_q \F$. As an example, for the inviscid Burgers equation one gets $\F=(q^2/2,q^2/2)$ and $\F'=(q,q)$. The complexity of the problem depends on the form of the flux function $\F$, as the characteristics are modified by the solution itself. Shock waves may originate even from an initial smooth profile thus requiring the employment of conservative numerical schemes to track them correctly. As already shown in \cite{scout1d2026}, classical $\SL$ schemes are not naturally apt to this purpose, since they are in general not conservative, while we aim at retrieving this fundamental property. Therefore, in what follows, we present the two-dimensional extension of the recently developed $\SCOUT$ (Semi-Lagrangian COnservative Unconditionally sTable) scheme for the general problem \eqref{eq:conslaw2d}.\\
	
	\subsection{Notation, mesh and semi-discrete form}\label{ssec:notMeshSemidiscr}
	\begin{figure}
		\centering
		\begin{tikzpicture}[
	line cap=round, line join=round,
	x=3.6cm, y=3.6cm,
	bordo/.style      = {black!100, line width=1.5pt},       %
	sottodiv/.style   = {black!100, line width=1.5pt, dashed},
	normale/.style    = {black!100, line width=1.0pt, densely dotted},   %
	nodo/.style       = {circle, draw=black!100, line width=0.9pt,
		fill=black!25, minimum size=6.6pt, inner sep=0pt},
	nodoR/.style      = {circle, draw=red!100, line width=0.9pt,
		fill=red!25, minimum size=6.6pt, inner sep=0pt},
	punto/.style      = {circle, fill=black, inner sep=0pt, minimum size=3pt},
	etichetta/.style  = {inner sep=0.8pt,font=\large},
	freccia/.style   = {-{Latex[length=2.6mm,width=2.2mm]}, line width=1.2pt},
	]
	
	\fill[green!35] (0.5,0.5) rectangle (1,1);
	
	\draw[bordo] (0,0) rectangle (1,1);
	\draw[bordo] (-0.25,0) -- (0,0);
	\draw[bordo] (0,-0.25) -- (0,0);
	\draw[bordo] (1.25,0) -- (1,0);
	\draw[bordo] (1,-0.25) -- (1,0);
	\draw[bordo] (-0.25,1) -- (0,1);
	\draw[bordo] (0,1.25) -- (0,1);
	\draw[bordo] (1.25,1) -- (1,1);
	\draw[bordo] (1,1.25) -- (1,1);
	
	\draw[freccia] (0.5,0) -> (0.5,-0.2);
	\draw[freccia] (0.5,1) -> (0.5,+1.2);
	\draw[freccia] (0,0.5) -> (-0.2,0.5);
	\draw[freccia] (1,0.5) -> (+1.2,0.5);
	
	\draw[sottodiv] (0.5,0) -- (0.5,1);
	\draw[sottodiv] (0,0.5) -- (1,0.5);

	\node[nodo] at (1,0) {};   \node[etichetta, below right] at (1.02,-0.02) {A};
	\node[nodo] at (1,1) {};   \node[etichetta, above right] at (1.02,1.02) {B};
	\node[nodo] at (1,1) {};   \node[etichetta, above right] at (0.85,0.86) {$\x_p$};
	
	\node[etichetta] at (0.75,0.75)   {$\cellpc$};
	\node[etichetta] at (0.4,0.42)   {$\cellc$};
	\node[etichetta] at (1.3,0.42)   {$\cell_d$};
	\node[etichetta] at (1.06,0.3)   {$f$};
	\node[etichetta] at (1.11,0.58)   {$\facenormalc$};
	
\end{tikzpicture}
		\hspace{1.cm}
		\begin{tikzpicture}[
	line cap=round, line join=round,
	x=1.75cm, y=1.75cm,
	griglia/.style   = {blue!100, line width=1.5pt},          
	nodo/.style      = {circle, draw=blue!100, line width=0.9pt,
		fill=blue!100, minimum size=4pt, inner sep=0pt},
	rossa/.style     = {red!100, line width=1.0pt},
	nodoR/.style     = {circle, draw=red!100, line width=0.9pt,
		fill=red!100, minimum size=4pt, inner sep=0pt},
	freccia/.style   = {-{Latex[length=2.6mm,width=2.2mm]}, line width=0.7pt},
	etichetta/.style = {font=\large},
	]
	
	\fill[blue!35] (0,0) rectangle (1,1);
	\fill[red!35]  (1.5,0.5) rectangle (2.5,1.5);
	
	\foreach \x in {0,1,2,3} \draw[griglia] (\x,0) -- (\x,3);
	\foreach \y in {0,1,2,3} \draw[griglia] (0,\y) -- (3,\y);
	
	\foreach \x in {0.5,1.5,2.5} \draw[rossa] (\x,0) -- (\x,3);
	\foreach \y in {0.5,1.5,2.5} \draw[rossa] (0,\y) -- (3,\y);

	\foreach \x in {0.5,1.5,2.5} \foreach \y in {0.5,1.5,2.5}
	\node[nodo] at (\x,\y) {};

	\foreach \x in {0,1,2,3} \foreach \y in {0,1,2,3}
	\node[nodoR] at (\x,\y) {};

	\node[etichetta, inner sep=1pt] at (0.7,0.62) {$\x_c$};
	\node[etichetta, inner sep=1pt] at (2.2,1.12) {$\x_p$};

\end{tikzpicture}
		\caption{Mesh and notation in the uniform Cartesian case. Left panel: cell, subcell, face and normals. Right panel: the primal mesh is composed by blue cells $\cellc$, having centers the blue points $\x_c$ and connecting the nodes $\x_p$, while the dual mesh is composed by red cell $\cell_p$, having centers the red points $\x_p$ and connecting the centroids $\x_c$.}
		\label{fig:primalDualMesh}
	\end{figure}
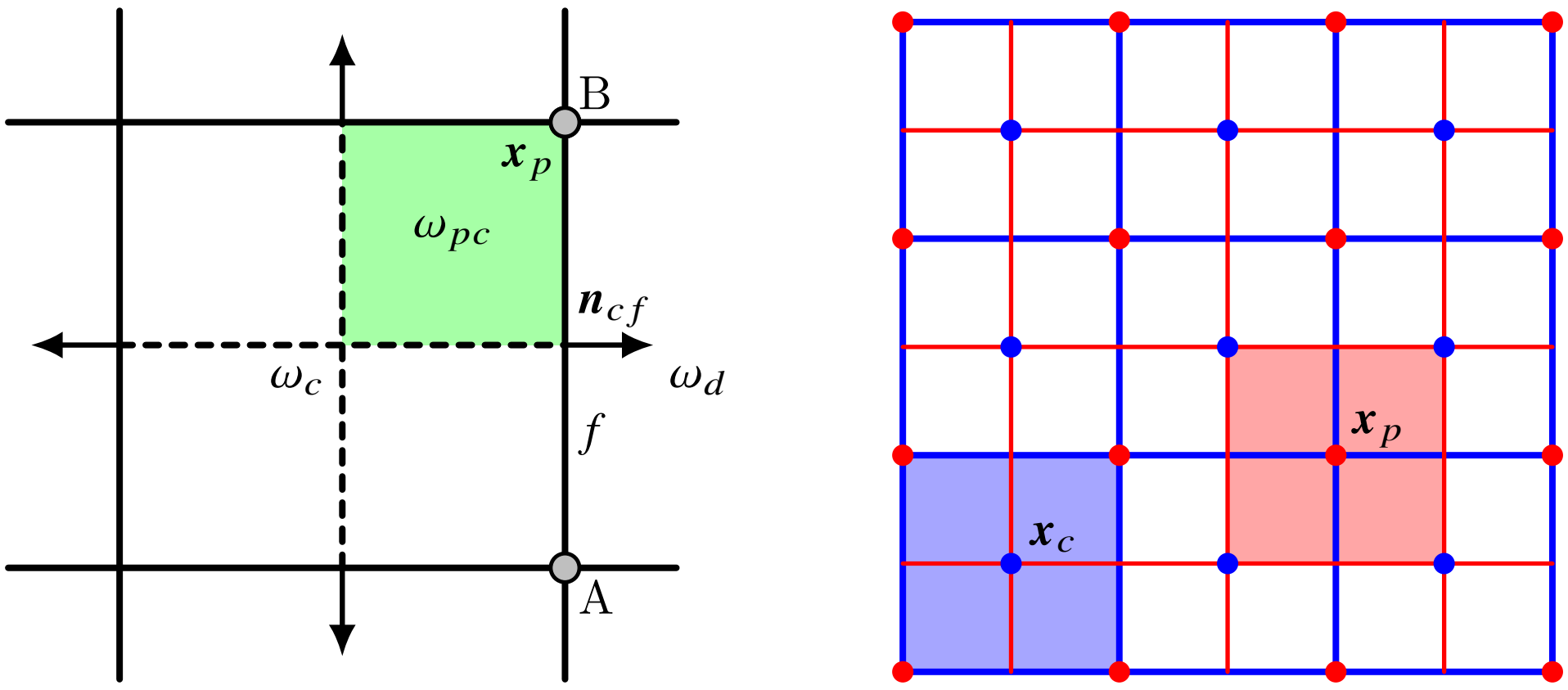
	Referring to \eqref{eq:conslaw2d}, we first discretize the problem in time. Let $\dt>0$ be a time step, $\tn = n\dt$ a uniform time grid with $n = 0, \ldots, N_T$, where $N_T = \lceil \frac{T}{\dt} \rceil$. We start by considering the semi-discrete form
	\begin{equation}\label{eq:semidiscr2d}
		q(\x,\tnn) = q(\x,\tn) - \ddiv\int_{\tn}^{\tnn} \F(q(\x,t)) \, \intd t,
	\end{equation}
	where we keep the time integral notation for the flux term, as it will be useful in the sequel.
	
	Let us now consider $\Omega \subset \Rtwo$ to be the two-dimensional computational domain. $\Omega$ is paved without gaps or overlaps by $N_c>0$ cells, which constitute the computational mesh. The set of all cells is denoted by $\mathcal{C}$ and the set of all nodes (vertices) is denoted by $\mathcal{P}$. A cell $\omega_c\in\mathcal{C}$ is identified by a unique index $1\leq c\leq N_c$ and is assumed to be a convex polygon of area $|\omega_c|$. The vertices of $\cellc$ constitute the set $\mathcal{P}(c)$ and its center is the cell centroid $\x_c= \frac{1}{\cellcarea}\int_{\cellc} \x \,\intd A$. Conversely, a node $\x_p\in\mathcal{P}$ is identified by a unique index $1\leq p \leq N_p$, where $N_p$ is the total number of mesh points, and $\mathcal{C}(p)$ will denote the set of cells attached to the node $\x_p$. We also introduce the set $\cellcfaces$ of the faces of cell $\cellc$. Each face $f\in\mathcal{F}(c)$ is characterized by its length $l_f$, its center $\x_f$, its outward unit normal $\facenormalc$, viewed from cell $c$, and its two end-points $A$ and $B$. The set of neighbouring cells of $\cellc$, namely those sharing a face with $\cellc$, is indicated by $\mathcal{N}(c)$. We point out that, with this notation, when $\cell_d\in\mathcal{N}(c)$ we have $\n_{df}=-\facenormalc$.
	
	In addition, we consider a dual mesh associated to the points $\mathcal{P}$, which will be employed when dealing with the discretization of the diffusion operator, see Section~\ref{sec:advdiff}. For each pair (point, cell), $(p,c)$, we define the subcell (or corner cell) $\cellpc$ as the quadrangle whose vertices are $\x_p$, the midpoints of the two faces of $\cellc$ impinging at $\x_p$, and the cell center $\x_c$. An example of the subcell tassellation in the uniform Cartesian case is depicted in Figure~\ref{fig:primalDualMesh} (left panel). For the pair $(p,c)$ we define the corner normal
	\begin{equation}\label{eq:cornerNormal}
		\n_{pc} \coloneqq \frac{\sum_{f\in\mathcal{F}(pc)} l_f\facenormalc}{\sum_{f\in\mathcal{F}(pc)}l_f},
	\end{equation}
	where $\mathcal{F}(pc)$ is the set of faces of cell $\cellc$ impinging at node $p$. In practice, $\n_{pc}$ plays the role of a normal vector to $\partial\cellpc$ at $\x_p$, where $\partial\cellpc$ denotes the boundary of the subcell $\cellpc$. Finally, 	
	$\mathcal{N}(p)$ is the set of cells $\cellc$ for which $\x_p\in\mathcal{P}(c)$, so that the dual cell $\cell_p$ can be defined as the union of the subcells $\cell_{pc}$, $c\in\mathcal{N}(p)$, hence $\lvert \cell_p \rvert = \sum_{c\in\mathcal{N}(p)} \lvert \cell_{pc} \rvert$. From simple geometric arguments, it follows that the corner normal to $\partial\cell_p$ at point $\x_c$ is $\n_{cp}=-\n_{pc}$. A representation of the primal and dual meshes is depicted in Figure~\ref{fig:primalDualMesh} (right panel) for the uniform Cartesian case treated in this work.	We also introduce the reference element $\omega_e$, which is the unit square $[0,1]^2$ with reference coordinates $\bm\xi=(\xi,\eta) \in [0,1]$.  
	
	We adopt a finite volume space discretization, so that, for each cell $\cellc$, the numerical solution is given by
	\begin{equation}
		\qavgc\coloneqq \frac{1}{\cellcarea} \int_{\cellc} q \intd A,
		\label{eqn.qFV}
	\end{equation}
	and consider its evolution in time. Note that, since we aim to achieve second order of accuracy, this is equivalent to evaluating the solution $q$ at $\x_c$. With this setting, and by further integrating \eqref{eq:semidiscr2d} over the cell $\cellc$, we can derive the conservative finite volume semi-discrete scheme
	\begin{equation}\label{eq:numSchemeGeneric}
		\qavgc^{n+1} = \qavgc^n - \frac{1}{\cellcarea} \int_{\tn}^{\tnn} \int_{\partial\cellc} \F \cdot \n \, \intd l \intd t, 
	\end{equation}
	or equivalently,
	\begin{equation}\label{eq:numSchemeGenericFaces}
		\qavgc^{n+1} = \qavgc^n - \frac{1}{\cellcarea} \sum_{f\in\cellcfaces} \int_{\tn}^{\tnn} \int_{f} \F \cdot \facenormalc \, \intd l \intd t, 
	\end{equation}
	by splitting the boundary integral along the faces of cell $\cellc$, and where $\qavgc^n=\qavgc(\tn)$. 
	
	We now define $H_f$ to be the space-time flux through the face $f\in\cellcfaces$, namely
	\begin{equation}\label{eq:Hflux}
		H_f \coloneqq \int_{\tn}^{\tnn} \int_{f} \F \cdot \facenormalc \, \intd l \intd t,
	\end{equation}
	and further simplify the semi-discrete form \eqref{eq:numSchemeGenericFaces} as
	\begin{equation}\label{eq:numSchemeGenericHflux}
		\qavgc^{n+1} = \qavgc^n - \frac{1}{\cellcarea} \sum_{f\in\cellcfaces} H_f. 
	\end{equation}
	It is thus clear from \eqref{eq:Hflux} and \eqref{eq:numSchemeGenericHflux} that the conservation of $q$ is guaranteed by construction because the computation of $H_f$ is associated to the face $f$ shared by two neighbouring cells that have opposite normals. Therefore, once we find a suitable and stable approximation $\hat{H}_f$ for the space-time flux $H_f$, a fully-discrete finite volume scheme in flux difference form, hence conservative, can be derived as
	\begin{equation}\label{eq:numScheme}
		\qavgc^{n+1} = \qavgc^n - \frac{1}{\cellcarea} \sum_{f\in\cellcfaces} \hat{H}_f.
	\end{equation}
	
	In what follows, we explain how to obtain the exact space-time fluxes $H_f$ in the two-dimensional setting, while their approximation $\hat{H}_f$ will be accounted later, in Section~\ref{sec:numApprox}.
	
	\subsection{Space-time flux through a face}\label{ssec:spaceTimeFlux}
	
	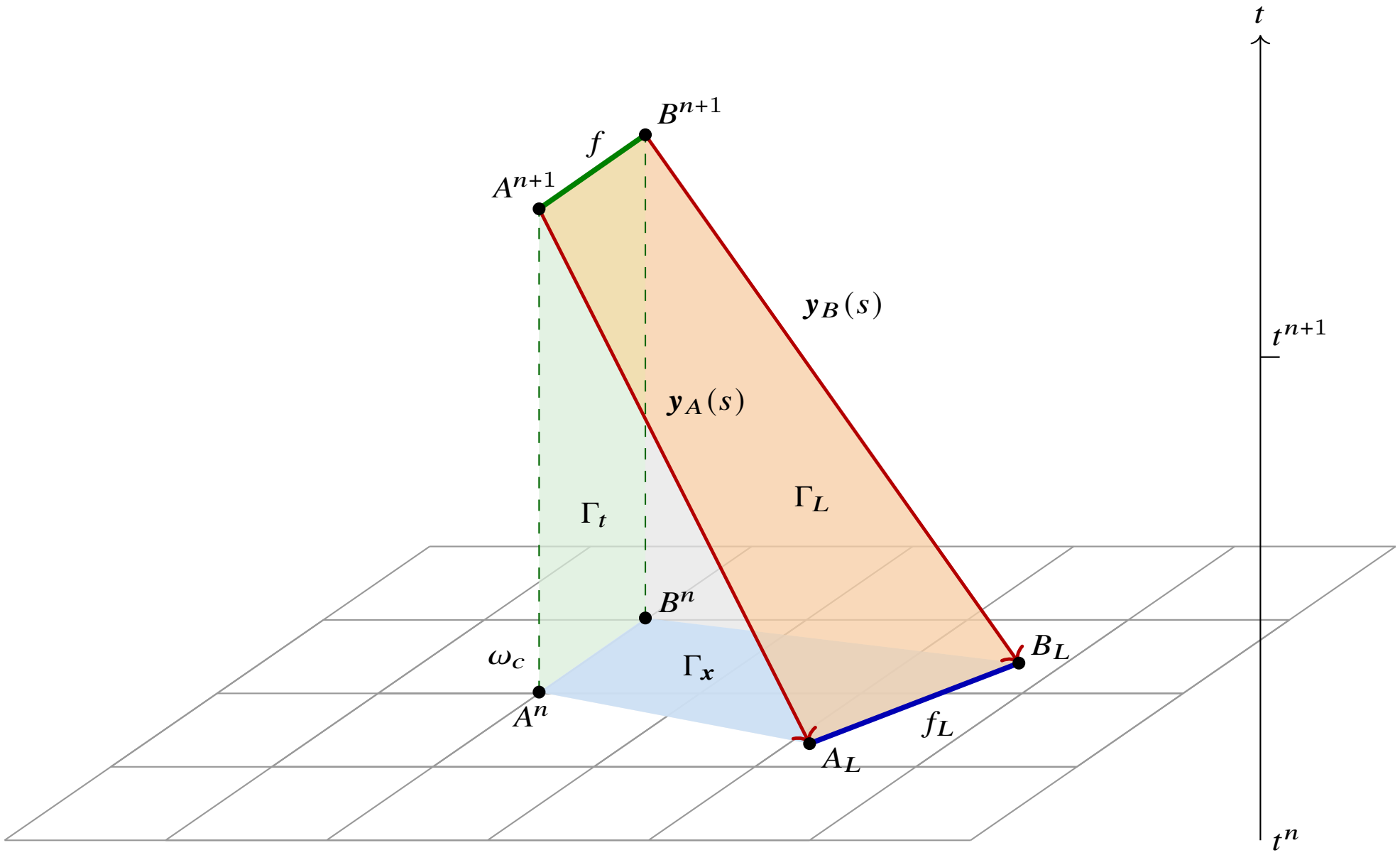
\begin{figure}[t]
		\centering
		\hspace*{-3cm}
		\begin{tikzpicture}[scale=1.5]
			\begin{tikzpicture}[scale=1.5]
	\tikzmath{\xa=2.32; \ya=0.92; \xb=2.98; \yb=1.38;}
	\tikzmath{\xal=4.0; \yal=0.6; \xbl=5.3; \ybl=1.1;}
	\tikzmath{\d=0.7; \h=3;}

	\draw[grid] (0.0000,0.0000) -- (1.9800,1.3680);
	\draw[grid] (1.0000,0.0000) -- (2.9800,1.3680);
	\draw[grid] (2.0000,0.0000) -- (3.9800,1.3680);
	\draw[grid] (3.0000,0.0000) -- (4.9800,1.3680);
	\draw[grid] (4.0000,0.0000) -- (5.9800,1.3680);
	\draw[grid] (5.0000,0.0000) -- (6.9800,1.3680);
	\draw[grid] (0.0000,0.0000) -- (5.0000,0.0000);
	\draw[grid] (0.6600,0.4560) -- (5.6600,0.4560);
	\draw[grid] (1.3200,0.9120) -- (6.3200,0.9120);
	\draw[grid] (1.9800,1.3680) -- (6.9800,1.3680);
	
	\draw[grid] (0.6600,0.4560) -- (2.6400,1.8240);
	\draw[grid] (1.6600,0.4560) -- (3.6400,1.8240);
	\draw[grid] (2.6600,0.4560) -- (4.6400,1.8240);
	\draw[grid] (3.6600,0.4560) -- (5.6400,1.8240);
	\draw[grid] (4.6600,0.4560) -- (6.6400,1.8240);
	\draw[grid] (5.6600,0.4560) -- (7.6400,1.8240);
	
	\draw[grid] (0.6600,0.4560) -- (5.6600,0.4560);
	\draw[grid] (1.3200,0.9120) -- (6.3200,0.9120);
	\draw[grid] (1.9800,1.3680) -- (6.9800,1.3680);
	\draw[grid] (2.6400,1.8240) -- (7.6400,1.8240);
	
	\draw[grid] (-1.0000,0.0000) -- (0.9800,1.3680);
	\draw[grid] (-0.3400,0.4560) -- (1.6400,1.8240);
	
	\draw[grid] (-1.0000,0.0000) -- (4.0000,0.0000);
	\draw[grid] (-0.3400,0.4560) -- (4.6600,0.4560);
	\draw[grid] (0.3200,0.9120) -- (5.3200,0.9120);
	\draw[grid] (0.9800,1.3680) -- (1.9800,1.3680);
	\draw[grid] (1.6400,1.8240) -- (2.6400,1.8240);

	\fill[facet]  (\xa,\ya) -- (\xb,\yb) -- (\xb,\yb+\h) -- (\xa,\ya+\h) -- cycle;
	\fill[side]   (\xa,\ya) -- (\xal,\yal) -- (\xa,\ya+\h) -- cycle;
	\fill[side]   (\xb,\yb) -- (\xbl,\ybl) -- (\xb,\yb+\h) -- cycle;
	\fill[bottom] (\xa,\ya) -- (\xb,\yb) -- (\xbl,\ybl) -- (\xal,\yal) -- cycle;
	\fill[charS]  (\xa,\ya+\h) -- (\xb,\yb+\h) -- (\xbl,\ybl) -- (\xal,\yal) -- cycle;

	\draw[dashed,green!40!black] (\xa,\ya) -- (\xa,\ya+\h)  (\xb,\yb) -- (\xb,\yb+\h);
	\draw[charl,->] (\xa,\ya+\h) -- (\xal,\yal);
	\draw[charl,->] (\xb,\yb+\h) -- (\xbl,\ybl);
	\draw[foot] (\xal,\yal) -- (\xbl,\ybl);
	\draw[face] (\xa,\ya+\h) -- (\xb,\yb+\h);

	\filldraw[black] (\xa,\ya+\h) circle (1pt);
	\filldraw[black] (\xb,\yb+\h) circle (1pt);
	
	\filldraw[black] (\xa,\ya) circle (1pt);
	\filldraw[black] (\xb,\yb) circle (1pt);

	\filldraw[black] (\xal,\yal) circle (1pt);
	\filldraw[black] (\xbl,\ybl) circle (1pt);

	\node at (\xa-0.05,\ya-0.15) {$A^n$};
	\node at (\xb+0.2,\yb+0.1) {$B^n$};
	
	\node at (\xa-0.09,\ya+\h+0.15) {$A^{n+1}$};
	\node at (\xb+0.28,\yb+\h+0.15) {$B^{n+1}$};
	
	\node at (\xa+0.35,\ya+\h+0.4) {$f$};
	
	\node at (\xal+0.2,\yal-0.1) {$A_L$};
	\node at (\xbl+0.2,\ybl+0.1) {$B_L$};
	\node at (\xal+0.8,\yal+0.12) {$f_L$};
	
	\node at (\xa-0.2,\ya+0.2) {$\cellc$};
	
	\node at (\xa+0.35,\ya+0.5*\h-0.4) {$\Gamma_t$};
	\node at (\xa+1.0,\ya+0.15) {$\Gamma_{\x}$};
	\node at (\xa+1.7,\ya+1.2) {$\Gamma_L$};
	
	\node at (\xa+1.05,\ya+1.8) {$\y_A(s)$};
	\node at (\xa+1.9,\ya+2.4) {$\y_B(s)$};
	
	\draw[->] (6.8000,0.0000) -- (6.8000,5.0000) node[above] {$t$};
	\node[right] at (6.8000,0.0000) {$t^n$};
	\node[right] at (6.8000,3.1500) {$t^{n+1}$};
	\draw (6.8000,3.0000) -- ++(0.12,0);
	
\end{tikzpicture}
		\end{tikzpicture}
		\caption{The Lagrangian space-time control volume $\domainlag$ in the uniform Cartesian case and with a velocity $\F'$ that does not depend explicitly on space and time.}
		\label{fig:domainLag}
	\end{figure}
	
	Let us consider the general problem \eqref{eq:conslaw2d}. By solving \eqref{eq:odeCharF}, for each point in the space-time domain we can trace backward the associated characteristic, along which the solution is advected, and that is, in general, a curved line connecting any departure point $\x^{n+1}\coloneqq(\x,\tnn)$ with its Lagrangian foot $\x_L\coloneqq(\y(\dt),\tn)$ over the time step $\dt$. 
	
	Now, in order to compute $H_f$, we consider the Lagrangian space-time control volume, which we denote by $\domainlag$, that is associated to a face $f\in\cellcfaces$ and, in particular, to the two end-points of the face, $A$ and $B$, and to their Lagrangian trajectories. In Figure~\ref{fig:domainLag} we show an example of $\domainlag$ in the uniform Cartesian setting and for a velocity $\F'=\F'(q)$. Note that, when the velocity explicitly depends on space and time, the trajectories and their projection onto the $\x$-plane, are no longer straight lines and $\domainlag$ is modified coherently. 
	
	Referring to Figure~\ref{fig:domainLag}, let us consider the two extrema of a face $f$ at time $\tnn$, namely $A^{n+1}$ and $B^{n+1}$. 
	Their projections at time $\tn$ are denoted by $A^n$ and $B^n$, and their associated Lagrangian feet are $A_L$ and $B_L$, respectively. We also denote the two trajectories connecting each Lagrangian pair by $\y_A(s)$ and $\y_B(s)$, $s\in[0,\dt]$, according to \eqref{eq:odeCharF}. Similarly, the foot edge corresponding to the backward tracking of the entire face $f$, namely $f$ at time $\tnn$, is denoted by $f_L$, while its tracing is $f(s)$. With the aid of Figure~\ref{fig:domainLag}, the space-time volume $\domainlag$ associated to $f$ is thus bounded by:
	\begin{itemize}[itemsep=2pt]
		\item the characteristic space-time surface $\Gamma_L$ defined by the backward tracking of the face $f$ (red surface);
		\item the bottom surface $\Gamma_{\x}\subset\mathbb R^2$ corresponding to the projection of $\Gamma_L$ onto the $\x$-plane at time $\tn$ (blue area);
		\item the $\x$-orthogonal surface $\Gamma_t\coloneqq f\times[\tn,\tnn]$, through which the flux $H_f$ passes (green surface);
		\item the corner surface $\Gamma_-$ bounded by the vertical segment $[A^n,A^{n+1}]$, the trajectory $\y_A(s)$ emanating from $A^{n+1}$, and its projection connecting the Lagrangian foot $A_L$ with $A^n$ (gray surface);
		\item the corner surface $\Gamma_+$, analogous to the one above, associated to the point $B^{n+1}$ and to its trajectory $\y_B(s)$ (gray surface).
	\end{itemize}	
	
	To compute $\Hflux$ and enforce conservation, we consider the integral of the PDE \eqref{eq:conslaw2d} over the domain $\domainlag$. The definition of the space-time divergence operator $\ggradxt \coloneqq (\nabla,\pder{t}{})$ and the use of Gauss theorem in the space-time framework thus give the equality
	\begin{align}
		0 = \int_{\domainlag}\pder{t}{q}+\ddiv \F\,\intd V &= \int_{\domainlag} \ddivxt (\F,q) \,\intd V\nonumber\\
		&= \int_{\Gamma_L} (\F,q) \cdot \n_L \, \intd A + \int_{\Gamma_{\x}} (\F,q) \cdot \n_{\x} \, \intd A + \int_{\Gamma_t} (\F,q) \cdot \n_t \, \intd A + I_{\pm},\label{eq:domainlagIntegral1}\\
		&= \int_{\Gamma_L} (\F,q) \cdot \n_L \, \intd A + \lambda \int_{\Gamma_{\x}} (\F,q) \cdot \n_{\x} \, \intd A + H_f + I_{\pm}, \label{eq:domainlagIntegral2}
	\end{align}
	where $I_{\pm}$ collects the contributes coming from the surfaces $\Gamma_{\pm}$, and the last integral over $\Gamma_t$ is substituted by $H_f$, as long as we introduce the sign $\lambda=\pm 1$ that determines whether the two normals, $\facenormalc$ and $\n_t$ are identical or opposite. In particular, $\lambda$ is positive where the face moves backward against $\facenormalc$, i.e. where the flow crosses the face in the direction of $\facenormalc$, and vice versa. Note that $\lambda$ does not appear in the first integral of \eqref{eq:domainlagIntegral2} over $\Gamma_L$ since the orientation of $\n_L$ is in agreement with the one of $\n_t$. On the other hand, $\n_{\x}=(\vec{0},-1)$ by construction, independently of the flow direction, hence the use of $\lambda$. 
	
	We define
	\begin{equation}\label{eq:integralsDef}
		I_{\x}\coloneqq \int_{\Gamma_{\x}} (\F,q) \cdot \n_{\x} \, \intd A \quad\text{and}\quad I_L\coloneqq \int_{\Gamma_L} (\F,q) \cdot \n_L \, \intd A,
	\end{equation}
	so that Gauss theorem simply reads
	\begin{equation}\label{eq:domainlagIntegral}
		0 = I_L + \lambda I_{\x} + H_f + I_{\pm},
	\end{equation}
	that clearly provides a way to exactly compute the space-time flux $H_f$. In particular, we can immediately write
	\begin{equation}\label{eq:integralXDef}
		I_{\x} = - \int_{\Gamma_{\x}} q \, \intd A,
	\end{equation}
	while the expression for $I_L$ is not as straightforward.
			
	\begin{remark}\label{rem:cornersurf}
		In equations \eqref{eq:domainlagIntegral1}, \eqref{eq:domainlagIntegral2} and \eqref{eq:domainlagIntegral}, we have deliberately summarized the contributions of the corner surfaces $\Gamma_{\pm}$ in the terms $I_{\pm}$ since they will cancel out in the update \eqref{eq:numSchemeGenericFaces}, making their computation not necessary. In fact, a corner $A$ of cell $\cellc$ belongs to two adjacent faces of $\cellc$, and its corner surface bounds the two control volumes $\domainlag$ of these faces.
		In the balance \eqref{eq:numSchemeGenericFaces} the two volumes are combined with the signs that make the union of the four $\domainlag$ of the cell a closed space-time region. The corner surface is interior to this region and appears twice with opposite orientations. Therefore, from now on, in order to lighten the description, the terms $I_{\pm}$ will be deliberately omitted. 
	\end{remark}
	
	Now, to compute $I_L$, we consider a parametrization of the face $f$ with $r\in[0,1]$, which induces the parametrization $X(r,s)$ of $\Gamma_L$ defined by
	\begin{equation}\label{eq:parametrizationGammaL}
		\X (r,s)=\big(\y(r,s),\,t^{n+1}-s\big), \quad (r,s)\in [0,1]\times[0,\dt],
	\end{equation}
	where $\y(r,s)$ describes the trajectory emanating from the point $A^{n+1}+r\left(B^{n+1}-A^{n+1}\right)$, see Equation \eqref{eq:odeCharF}, and $\partial_s \y = -\F'$. 
	The tangent vectors are $\t_s=(-\F',-1)$ and $\t_r=(\bm\tau,0)$, where $\bm\tau=\partial_r\y$, and their cross product is
	\begin{equation}\label{eq:crossprodL}
		\t_r\times\t_s = \big(\bm\nu,\,-\F'\cdot\bm\nu\big),\qquad \bm\nu = (\tau_y,\,-\tau_x).
	\end{equation}
	The surface element and the unit normal are
	\begin{equation}
		\intd A = \lvert\t_r\times\t_s\rvert \quad \text{and} \quad \n_L = \frac{\t_r\times\t_s}{\lvert\t_r\times\t_s\rvert},
	\end{equation}
	that implies 
	\begin{equation}\label{eq:normalGammaL}
		\n_L \intd A = \t_r\times\t_s \, \intd r \intd s,
	\end{equation}
	with the cross product given by \eqref{eq:crossprodL}.
	Then, we can write the integral over the Lagrangian surface as
	\begin{equation}\label{eq:integralLag}
		I_L = \int_{\Gamma_L} (\F,q) \cdot \n_L \, \intd A = \int_{\Gamma_L} \bm g(q) \cdot \bm \nu \, \intd r \intd s,
	\end{equation}
	where
	\begin{equation}\label{eq:gfield}
		\bm g(q) = \F(q) - q\,\F'(q),
	\end{equation}
	that is in practice the flux seen by an observer moving with the characteristic speed.

	In the linear case \eqref{eq:adv2d}, $\F'=\u$ and $\bm g = q\u - q\u = 0$, thus $I_L=0$ and only the integral $I_{\x}$, over the swept region $\Gamma_{\x}$, contributes. In other words, the space-time flux $H_f$ can be computed just relying on spatial information at time $\tn$. On the other hand, and as already observed in \cite{preda2025surface}, this is not the case for nonlinear fluxes since in general $\F'\neq \F/q$. As an example, for Burgers equation $\F'=q$ and $\bm g(q) = (-q^2/2,-q^2/2)$.
	
	\begin{remark}
		We point out that, in previous works \cite{QuiShu2011,ConsSL2021}, instead of the characteristic speed $\F'$, the trajectory equation was governed by a pseudo-characteristic speed inferred from the conservative formulation as $\F/q$, so that $I_L$ vanished also in the nonlinear case.
	\end{remark}
	
	The computation of $H_f$ in the general nonlinear case is thus based on the evaluation of the two integrals $I_{\x}$ and $I_L$, the second one requiring an integral computation over the Lagrangian surface $\Gamma_L$, as stated by \eqref{eq:integralLag}. In particular, relying on the parametrization \eqref{eq:parametrizationGammaL} of $\Gamma_L$, we can write
	\begin{equation}\label{eq:integralLagComputation}
		I_L = \int_0^1 \int_0^{\dt} \bm g(q(\y(r,s),\tnn-s)) \cdot \bm \nu(r,s) \,\intd s\intd r,
	\end{equation}
	where we note that $\bm \nu$ is the non-normalized normal to the edge $f(s)$ at time $\tnn-s$ whose modulus, according to \eqref{eq:crossprodL}, is $\lvert\bm\tau\rvert$, so that $\lvert\bm\tau\rvert\intd r$ is the length element of the edge $f(s)$. Moreover, we note that $q$ is constant along the characteristics, and since $\F'=\F'(q)$, the characteristics are straight lines, that implies $\bm\tau$ to be linear in $s$. This observation results in an exact computation of the integral in \eqref{eq:integralLagComputation}, by means of the trapezoidal rule, as
	\begin{equation}\label{eq:integralLagComputationFinal}
		I_L = \dt \int_0^1 \bm g(q(\x_L(r))) \cdot \bar{\bm\nu}(r) \,\intd r, \quad \bar{\bm\nu}(r)=\frac{1}{2}\left( \bm\nu (B^{n+1}-A^{n+1}) + \bm\nu(y'(r)) \right), 
	\end{equation}
	where $\x_L(r)$, $r\in[0,1]$, describes the foot edge $f_L=f(\dt)$, at time $\tn$. Moreover, we point out that \eqref{eq:integralLagComputationFinal} provides an explicit expression for $I_L$, since everything is computed at time $\tn$, when the solution is known.
	
	In conclusion, rearranging the terms in \eqref{eq:domainlagIntegral}, we get an exact and explicit computation of the space-time flux $H_f$ as 
	\begin{equation}\label{eq:HfluxComputationFinal}
		H_f = - \lambda I_{\x} - I_L,
	\end{equation}
	where $I_{\x}$ is given by \eqref{eq:integralXDef}, while $I_L$ is computed via \eqref{eq:integralLagComputationFinal} in the general nonlinear case and is zero in the linear one. Note that, so far, no numerical approximation has been involved, yet. Indeed, the derivation of the fully discrete scheme will be described in the next section by introducing suitable techniques to compute the numerical fluxes $\hat{H}_f\approx H_f$, appearing in \eqref{eq:numSchemeGenericHflux}.
	
	\section{Numerical approximation}\label{sec:numApprox}
	The discretization $\hat{H}_f$ of the flux $H_f$ given by \eqref{eq:HfluxComputationFinal} requires the following main ingredients:
	\begin{itemize}
		\item a spatial reconstruction operator $\rec\left[ \bar{V}^n \right]$ from the cell values $\bar{V}^n=\{ \bar{v}^n_c\}$, at time $\tn$, which will be used both for the solution and for the velocity;
		\item the computation of the Lagrangian feet $\{ \x_L \}_{\x\in\domain}$ by integrating the system of characteristics \eqref{eq:odeCharF};
		\item similarly, the computation of the foot edge $f_L$ by integrating \eqref{eq:odeCharF} over the entire face $f$;
		\item a suitable partitioning and a quadrature rule for the approximation of the space integral $I_{\x}$, defined by \eqref{eq:integralXDef};
		\item a quadrature rule on the foot edge to approximate the integral $I_L$, defined by \eqref{eq:integralLagComputationFinal}.
	\end{itemize}
	We point out that, in this work, we rely on a uniform Cartesian space discretization and we aim at designing a second order accurate scheme in both space and time.
	
	\subsection{Reconstruction operator}\label{ssec:reconstruction}
	
	We start by describing the space reconstruction operator, as it will be useful in the sequel for the numerical approximation of both the trajectory and the integrals constituting $H_f$. At each time step, given the average cell values $\bar{V}^n$, we define the cellwise linear reconstruction
	\begin{equation}\label{eq:rec}
		\rec_c\left[\bar{V}^n \right](\x) \coloneqq \bar{v}_c^n + \bm\sigma_c\,(\x-\x_c),
	\end{equation}
	where $\bm\sigma_c$ is the slope, which undergoes the  $\operatorname{minmod}$ limiter in case of discontinuous solutions:
	\begin{equation}\label{eq:minmod}
		\bm\sigma_c = \operatorname{minmod}\left( \left\{\frac{\bar{v}^n_d-\bar{v}^n_c}{\Delta \bm x}\right\}_{d\in\mathcal{N}_c} \right), \quad 
		\operatorname{minmod}(a,b) = \begin{cases}\operatorname{sign}(a)\min(|a|,|b|) & ab>0,\\ 0 & ab\le0,\end{cases},
	\end{equation}
    where $\mathcal{N}_c$ is the set of neighbouring cells of $\cellc$.
	
	The global reconstruction operator $\rec$ thus relies on the reconstruction $\rec_c$ defined on each cell $\cellc$ by \eqref{eq:rec}, therefore it is in general discontinuous across cell edges and of order two. In our scheme, $\rec$ plays a role in the computation of the integrals $I_x$, $I_L$ and in the approximation of the velocity field. In fact, also in the linear case, this latter is reconstructed from its cell values giving a cellwise linear field with constant Jacobian $J_c=\nabla\u_c$.
	
	\subsection{Computation of the Lagrangian feet}\label{ssec:feetComputation}
	
	\paragraph{Linear case: third-order Taylor expansion of the trajectory.} In the linear case, integrating \eqref{eq:odeCharLinear} is straightforward since the velocity $\u(\x,t)$ is prescribed. In particular, when $\u(\x,t)=\Bar{\u}$ is constant, we can exactly compute
	\begin{equation}\label{eq:RKconst}
		\x_L = \x - \Bar{\u}\dt.
	\end{equation}
	Otherwise, we assume the velocity to be explicitly dependent on space and constant in time, so that the characteristic trajectory can be solved numerically using a high-order Taylor method, see \cite{Voronoi,Voronoi-DivFree,TB19}. In addition, according to the test cases reported in Section~\ref{sec:numTests}, we will limit our description to a linear velocity field, with constant Jacobian, and refer the reader to \cite{TB19} for further details about more general cases.
	
	For such a velocity field the backward trajectory $\y(s)$, $s\in[0,\dt]$, solves
	\begin{equation}\label{eq:odeSteady}
		\frac{\intd\y}{\intd s} = -\u(\y(s)),\qquad \y(0)=\x.
	\end{equation}
	Differentiating along the trajectory, and via the \emph{Cauchy-Kovalevskaya} procedure, one gets $\ddot{\y} = J\u$ and $\dddot{\y}=-JJ\u$, due to the fact that the Jacobian is constant.
	The solution $\y_{k+1}$ of \eqref{eq:odeSteady}, at the new time $s_{k+1}$ then reads
	\begin{equation}\label{eq:taylorOdeSteady}
		\y_{k+1} = \y_{k} - \u\,\ds + \frac12\,J\u\,\ds^2 - \frac16\,JJ\u\,\ds^3 + \Ogrande(\ds^4),
	\end{equation}
	where $\u$, $J$ are evaluated at the previous time $s_k$, at $\y_k$, and where the index $k$ represents the iteration number if a sub-time stepping $\ds=s_{k+1}-s_k$ is chosen for the approximation of the time-step interval $[0,\dt]$. Note that, when $\y_k$ is located in the interior part of a cell, the reconstruction $\rec\left[ \bar{\bm U}^n \right]$ (see Section~\ref{ssec:reconstruction}) can be directly employed to compute the coefficients in \eqref{eq:taylorOdeSteady}. Otherwise, when $\y_k$ lies on the boundary of the cell, as for $k=0$, these coefficients are computed by averaging their values given by the cells sharing the point $\y_k$. 
	
	Now the idea is to consider a sub-time stepping governed by mesh intersections, i.e. we update the trajectory and compute a new $\y_{k+1}$, from $\y_k$, each time the trajectory reaches a physical boundary or crosses an internal element boundary. Therefore, we do not fix $\ds$ in \eqref{eq:taylorOdeSteady} \emph{a priori}, but this is taken as the maximum admissible one, namely greater than zero, before an intersection occurs. As described in \cite{TB19}, this algorithm can be implemented in a very simple and efficient way by relying on a linear mapping from the physical system to the reference one. Once we rewrite \eqref{eq:taylorOdeSteady} in the reference space, we can explicitly characterize all the possible intersections with the reference boundaries. In the uniform Cartesian case, this is even simpler because the map is exact and the boundaries are trivial. We proceed in this way:
	\begin{enumerate}[itemsep=1pt]
		\item first, we locate $\y_k$ in a cell $\cell_{c_k}$ depending on the averaged velocity obtained from neighbours, when $k=0$, or on the boundary intersected by the incoming trajectory, when $k>0$, and we set $\ds=\dt-s_k$;
		\item we compute the reference position $\bm\xi_k$ of $\y_k$, via the linear mapping, and the coefficients of \eqref{eq:taylorOdeSteady} in the reference space, via the reconstruction $\rec_{c_k}\left[ \bar{\bm U}^n \right]$;
		\item we solve \eqref{eq:taylorOdeSteady} in the reference space to get $\bm\xi_{k+1}$ that can lie either inside the reference element or on a boundary;
		\item if $\bm\xi_{k+1}$ is inside the element, then the foot of the characteristic $\x_L$ is found, otherwise we start again from 1, setting $\y_{k+1}=\x(\bm\xi_{k+1})$, $\ds=\dt-s_{k+1}$, and identifying $\cell_{c_{k+1}}$, until the final time $\dt$ is reached. 
	\end{enumerate}	
	We point out that the choice of the element $\cell_{c_{k+1}}$ that must be considered in order to follow the trajectory is extremely easy and efficient: indeed, once we find the first admissible intersection with the boundaries of the reference element $\cell_e$, we know the edge $j$ hit from the trajectory. As a consequence, for the next iteration, we take $\cell_{c_{k+1}}$ as the neighbour of $\cell_{c_{k}}$ through edge $j$ (see \cite{TB19} for further details).
	
	\begin{remark} With the above procedure, all the cells sharing a corner compute the same foot, which is essential for conservation. The local error of \eqref{eq:taylorOdeSteady} is $\Ogrande(\ds^4)$, namely $\Ogrande(\dt^4)$, for a linear steady velocity field, which is more than required for second order of accuracy. However, the higher accuracy, together with the sub-time stepping, safely prevents us from the formation of strong spurious spiraling that could arise, for instance, in the rigid body rotation or swirling deformation test, see Section~\ref{sec:numTests}. 
	\end{remark}
		
	\paragraph{Nonlinear case: scalar equation for the transported value.}
	For a nonlinear flux $\F=\F(q)$, we exploit the fact that $q$ is constant along the straight characteristic emanating from $\x$, thus its foot satisfies
	\begin{equation}
		\x_L = \x - \F'(q^*)\,\dt,\qquad q^* = \recoperator (\x_L),
	\end{equation}
	being $\recoperator$ the cellwise linear reconstruction operator obtained from the numerical solution at time $\tn$, i.e. $\bar{Q}^n=\{ \bar{q}^n_c\}$, as described in Section~\ref{ssec:reconstruction}. Now, instead of solving a $2\times2$ nonlinear system for $\y$, we solve the scalar equation for the transported value $q^*$:
	\begin{equation}
		\label{eq:phi}
		\varphi(q^*) = q^* - \rec\left[\Qavg^n\right]\big(\x - \F'(q^*)\,\dt\big) = 0,
		\qquad
		\varphi'(q^*) = 1 + \dt\,\nabla \rec\left[\Qavg^n\right](\x_L)\cdot\F''(q^*).
	\end{equation}
	
	\begin{proposition}
		Let $q_{\rm min}\le \rec\left[\Qavg^n\right]\le q_{\rm max}$ in the region reached by the characteristics.
		Then $\varphi(q_{\rm min})\le0\le\varphi(q_{\rm max})$ and \eqref{eq:phi} has a root in $[q_{\rm min},q_{\rm max}]$.
		If $\varphi'>0$, the root is unique.
		The condition $\varphi'>0$, i.e.\ $1+\dt\,\nabla q\cdot\F''(q)>0$, is the condition that the characteristics do not cross during the time step (positive Jacobian of the map $\bm x\mapsto\bm y$ restricted to the direction of $\nabla q$).
	\end{proposition}
	
	The bracket $[q_{\rm min},q_{\rm max}]$ is computed once per time step from the values of the reconstruction at the cell corners, which is where a linear function attains its extrema, and from the boundary state. In particular, with a prescribed boundary state, this interval is enlarged by half its width on each side.
	The root is then found by Newton method safeguarded by bisection:
	\begin{enumerate}[itemsep=1pt]
		\item start from $q^*_0 = \rec\left[\Qavg^n\right](\x)$, projected onto the bracket;
		\item at each iteration compute $\x_k=\x-\F'(q^*_k)\dt$, locate $\x_k$ in the mesh, evaluate $\varphi$ and $\varphi'$;
		\item shrink the bracket with the sign of $\varphi(q^*_k)$;
		\item take the Newton step $q^*_{k+1} = q^*_k-\varphi/\varphi'$; if $\varphi'\le0$ or if the Newton step leaves the bracket, then take the midpoint of the bracket;
		\item stop when $|\varphi|$ or the width of the bracket is below $10^{-12}$.
	\end{enumerate}
	Because the reconstruction is discontinuous, $\varphi$ may jump, and even change its sign. In this latter case, the bisection converges to the jump and this occurs when the foot lies on a cell edge and $q^*$ is a value between the two one-sided limits.
	Outside the computational domain, $\recoperator$ and $\nabla \recoperator$ are replaced by the boundary state and its gradient, respectively.
	Finally, note that the method returns both the foot $\x_L$ and the value $q^*$ carried by the characteristic, where this latter is then used in the computation of $I_L$, see \eqref{eq:integralLagComputationFinal}, without further evaluations of $\rec\left[\Qavg^n\right]$.
	
	\paragraph{Location of the feet.} Each foot is located on the mesh by walking from the starting cell through the neighbours in the direction of the point, which returns the index of the cell containing it as well as its local coordinates. This procedure is designed in view of a natural extension of the method to general unstructured meshes, that will be part of future developments. %
	
	\subsection{Computation of the Lagrangian edge}\label{ssec:edgeComputation} 
\begin{figure}[t]
		\centering
		\begin{tikzpicture}[scale=1.8]
	\draw[grid] (0,0) grid (4,3);
	\fill[bottom] (0.7000,0.3500) -- (3.0000,1.0000) -- (3.0000,2.0000) -- (1.5500,2.3500) -- (1.4922,2.3195) -- (1.4362,2.2880) -- (1.3822,2.2555) -- (1.3300,2.2220) -- (1.2797,2.1875) -- (1.2312,2.1520) -- (1.1847,2.1155) -- (1.1400,2.0780) -- (1.0972,2.0395) -- (1.0562,2.0000) -- (1.0172,1.9595) -- (0.9800,1.9180) -- (0.9447,1.8755) -- (0.9112,1.8320) -- (0.8797,1.7875) -- (0.8500,1.7420) -- (0.8222,1.6955) -- (0.7963,1.6480) -- (0.7722,1.5995) -- (0.7500,1.5500) -- (0.7297,1.4995) -- (0.7112,1.4480) -- (0.6947,1.3955) -- (0.6800,1.3420) -- (0.6672,1.2875) -- (0.6562,1.2320) -- (0.6472,1.1755) -- (0.6400,1.1180) -- (0.6347,1.0595) -- (0.6312,1.0000) -- (0.6297,0.9395) -- (0.6300,0.8780) -- (0.6322,0.8155) -- (0.6362,0.7520) -- (0.6422,0.6875) -- (0.6500,0.6220) -- (0.6597,0.5555) -- (0.6713,0.4880) -- (0.6847,0.4195) -- cycle;
	\draw[densely dashed,black!60] (0.7000,0.3500) -- (1.5500,2.3500);
	\draw[foot] (0.7000,0.3500) -- (0.6847,0.4195) -- (0.6712,0.4880) -- (0.6597,0.5555) -- (0.6500,0.6220) -- (0.6422,0.6875) -- (0.6362,0.7520) -- (0.6322,0.8155) -- (0.6300,0.8780) -- (0.6297,0.9395) -- (0.6312,1.0000) -- (0.6347,1.0595) -- (0.6400,1.1180) -- (0.6472,1.1755) -- (0.6562,1.2320) -- (0.6672,1.2875) -- (0.6800,1.3420) -- (0.6947,1.3955) -- (0.7113,1.4480) -- (0.7297,1.4995) -- (0.7500,1.5500) -- (0.7722,1.5995) -- (0.7963,1.6480) -- (0.8222,1.6955) -- (0.8500,1.7420) -- (0.8797,1.7875) -- (0.9112,1.8320) -- (0.9447,1.8755) -- (0.9800,1.9180) -- (1.0172,1.9595) -- (1.0562,2.0000) -- (1.0972,2.0395) -- (1.1400,2.0780) -- (1.1847,2.1155) -- (1.2313,2.1520) -- (1.2797,2.1875) -- (1.3300,2.2220) -- (1.3822,2.2555) -- (1.4363,2.2880) -- (1.4922,2.3195) -- (1.5500,2.3500);
	\draw[charl,->] (3.0000,1.0000) -- (0.7000,0.3500);
	\draw[charl,->] (3.0000,1.5000) -- (0.7500,1.5500);
	\draw[charl,->] (3.0000,2.0000) -- (1.5500,2.3500);
	\draw[face] (3.0000,1.0000) -- (3.0000,2.0000);
	\fill (3.0000,1.0000) circle (1.1pt) node[below right] {$A^n$};
	\fill (3.0000,2.0000) circle (1.1pt) node[above right] {$B^n$};
	\fill (3.0000,1.5000) circle (1.1pt) node[right] {$M^n$};
	\fill (0.7000,0.3500) circle (1.1pt) node[below left] {$A_L$};
	\fill (1.5500,2.3500) circle (1.1pt) node[above left] {$B_L$};
	\fill (0.7500,1.5500) circle (1.1pt) node[left] {$M_L$};
	\draw[red!70!black,thick] (0.7000,0.3500) circle (1.0pt);
	\draw[red!70!black,thick] (0.7500,1.5500) circle (1.0pt);
	\draw[red!70!black,thick] (1.5500,2.3500) circle (1.0pt);
	\draw[->,thick,blue!70!black] (0.7000,0.3500) -- ++(0.4383,0.1018);
	\draw[->,thick,blue!70!black] (0.7500,1.5500) -- ++(0.4141,-0.1760);
	\draw[->,thick,blue!70!black] (1.5500,2.3500) -- ++(0.2046,-0.4008);
\end{tikzpicture}
		\caption{Parabolic foot edge (blue) through the feet $A_L$, $M_L$, $B_L$ of the characteristics (red) of the corners and of the midpoint of the face $f$ (green). Light blue: the swept region $\Gamma_{\x}$; dashed: the chord $A_LB_L$. The three feet (red circles) are the nodes of the Simpson rule on the characteristic surface.}
		\label{fig:simpson}
	\end{figure}
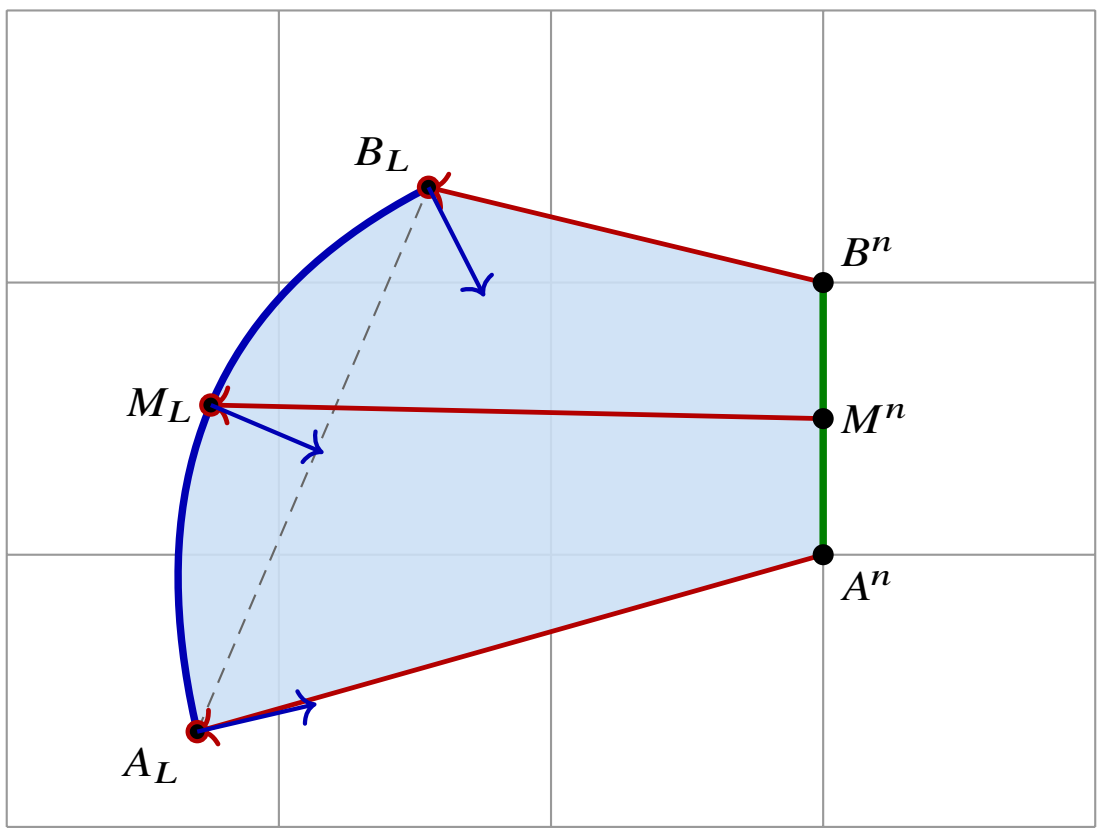

The foot edge $f_L$ is the image of the face under the backward characteristic map.
	In the nonlinear case, $f$ is parametrized by $r\in[0,1]$, and we consider
	\begin{equation}
		f_L(r) = \x(r)-\F'\big(q^*(r)\big)\dt,
	\end{equation}
	which bends when $\F'$ varies along the face and $\dt$ is large. Replacing it by the chord $A_LB_L$ introduces an area error proportional to the sagitta of $f_L$, which grows with the CFL number and degrades the accuracy at large time steps.
	Therefore the characteristic of the face midpoint $M^{n+1} = \frac12(A^{n+1}+B^{n+1})$ is also traced back, which gives its foot $M_L$ and its transported value $q^*_M$. Consequently, the foot edge is approximated by the parabola
	\begin{equation}\label{eq:parab}
		\y(r) = (1-r)(1-2r)\,A_L + 4r(1-r)\,M_L + r(2r-1)\,B_L,\qquad r\in[0,1],
	\end{equation}
	see Figure~\ref{fig:simpson}, and its tangent is linear in $r$:
	\begin{equation}
		\y'(0) = -3A_L+4M_L-B_L,\qquad \y'(\tfrac12) = B_L-A_L,\qquad \y'(1)=A_L-4M_L+3B_L .
	\end{equation}
	Note that $M^{n+1}$ depends only on the face geometry, so the two cells sharing the face compute the same parabola, as for the case when only the corners $A^{n+1}$ and $B^{n+1}$ are considered. Moreover, we point out that in the linear case the foot edge is the chord $A_LB_L$, which is exact, for instance, for rigid motions. %
	
	\subsection{Integral over the swept region}\label{ssec:spaceIntegral}
	
	We now turn our attention to the computation of the space integral $I_{\x}$, given by \eqref{eq:integralXDef}. The swept region $\Gamma_{\x}$ is described by the closed polygon
	\begin{equation}
		A_L,\ A_n,\ B_n,\ B_L,\ \y(r_{K-1}),\ \dots,\ \bm y(r_1),\qquad r_k = k/K,
	\end{equation}
	in which the parabolic foot edge is replaced by $K$ straight segments ($K=8$ in the computations; the chord, $K=1$, in the linear case).
	Its orientation gives the sign $\lambda$ of the flux. %
	Note also that the polygon may be non-convex and, for large time steps or strong shear, even self-intersecting. However, the integral is always understood with the signed area (winding number), which is what Gauss theorem \eqref{eq:domainlagIntegral2} requires.
	
\begin{figure}[t]
		\centering
		\begin{tikzpicture}[scale=1.8]
\fill[cA] (0.6,0.5) -- (3,1) -- (3,2) -- (1.3,2.4) -- cycle;
\fill[blue!35] (1,1) -- (2,1) -- (2,2) -- (1.1526,2) -- (1,1.5857) -- cycle;
\draw[black!70,thin] (1,1) -- (2,2)  (1,1) -- (1.1526,2);
\draw[grid] (0,0) grid (4,3);
\draw[foot] (0.6,0.5) -- (3,1) -- (3,2) -- (1.3,2.4) -- cycle;
\draw[face] (3,1) -- (3,2);

\fill (1.66667,1.33333) circle (0.7pt);
\fill (1.38420,1.66667) circle (0.7pt);
\fill (1.05087,1.52857) circle (0.7pt);

\node[below right] at (3,1) {$A_n$};
\node[above right] at (3,2) {$B_n$};
\node[below left] at (0.75,0.5) {$A_L$};
\node[above left] at (1.4,2.4) {$B_L$};
\node[blue!50!black] at (1.65,1.15) {\small $\Gamma_{\x}\cap\cellc$};
\end{tikzpicture}
		\caption{Exact cellwise integration: the swept region $\Gamma_{\x}$ (light blue area) is clipped against each cell; the piece in one cell $\Gamma_{\x}\cap\cellc$ (dark blue area) is split into a fan of triangles, each integrated with the barycenter rule (black dots).}
		\label{fig:clip}
	\end{figure}
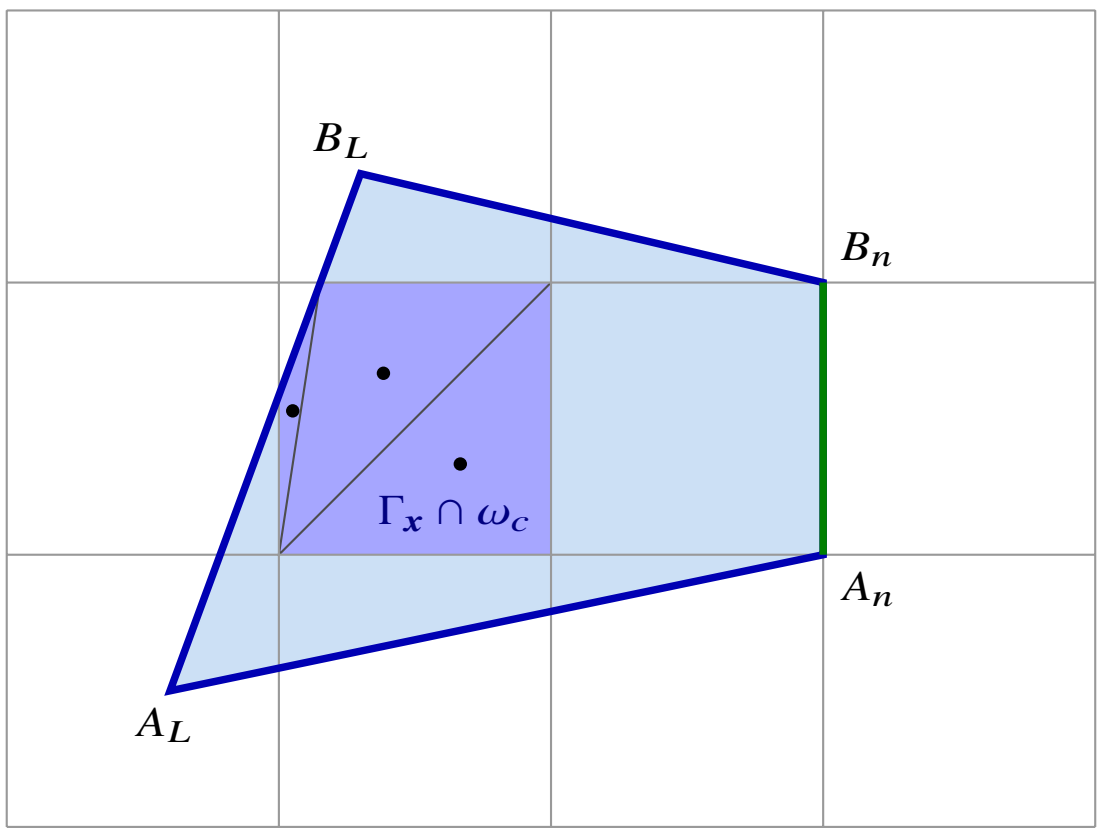

	\paragraph{Exact cellwise integration.}
	The reconstruction $\recoperator$ is discontinuous across the cell edges, so a quadrature rule applied to the whole polygon would not be consistent.
	Instead, $\Gamma_{\x}$ is intersected with every cell $\cellc$, as shown in Figure~\ref{fig:clip}, so that:
	\begin{equation}
		\int_{\Gamma_{\x}} \recoperator(\x)\,\intd A = \sum_c \int_{\Gamma_{\x}\cap\cellc} \recoperatorc (\x) \, \intd A .
	\end{equation}
	The partition $\Gamma_{\x}\cap\cellc$ is obtained with the Sutherland--Hodgman algorithm \cite{clipping}, by clipping the polygon successively against the half-planes $\Pi^-_{cf}=\{\x\in\domain: \facenormalc\cdot(\x-\x_f) \le 0\}$, $f\in\mathcal{F}(c)$, that define the cell $\cellc$. In the uniform Cartesian case this results in clipping against the four half-planes $x\ge x_{\imm}$, $x\le x_{\ipm}$, $y\ge y_{\jmm}$, $y\le y_{\jpm}$, where the cell and its boundaries are identified by the pairs $(i,j)$ and $(i\pm 1/2,j\pm 1/2)$, respectively. In any case, since the clipping region is convex, the algorithm is valid for any subject polygon, including non-convex and folded ones.
	Each partition is then split into a fan of triangles from its first vertex, as depicted in Figure~\ref{fig:clip}.
	Finally, on each triangle $T$, the second order barycenter rule is applied, that is
	\begin{equation}\label{eq:triangleIntegralWithBary}
		\int_T \recoperatorc(\x)\intd A = |T|\, \recoperatorc(\x_b),\qquad \x_b=\tfrac13(V_1+V_2+V_3).
	\end{equation}
	In \eqref{eq:triangleIntegralWithBary}, $V_{1,2,3}$ are the vertices of the triangle $T$ and $|T|=\frac12\big[(V_2-V_1)\times(V_3-V_1)\big]$ is its signed area, which is exact due to the linearity of $\recoperatorc$.
	The result is the exact integral of the reconstruction over the polygon and we point out again that cells and triangles are selected by the geometry alone so the two cells sharing a face compute the same flux.
	Moreover, cells of the bounding box outside the domain are ghost cells, on which the boundary state is integrated, see the description of boundary conditions in Section~\ref{sec:numTests}. %

	\subsection{Integral over the characteristic surface}\label{ssec:surfChar}
	It only remains to describe the numerical approximation of $I_L$ that serves for the computation of $H_f$, in \eqref{eq:HfluxComputationFinal}. In the nonlinear case, since $q$ is constant along each characteristics, and the characteristics are straight lines, an exact expression for $I_L$ is given by \eqref{eq:integralLagComputationFinal}.
	The integral along the edge is then computed with the Simpson rule on the foot edge $f_L$, which is given by the parabola \eqref{eq:parab}, so that
	\begin{equation}
		\label{eq:simpson}
		I_L \approx \frac{\dt}{6}\Big[\bm g(q^*_A)\cdot\bar{\bm\nu}(0) + 4\,\bm g(q^*_M)\cdot\bar{\bm\nu}(\tfrac12) + \bm g(q^*_B)\cdot\bar{\bm\nu}(1)\Big],
	\end{equation}
	with the values $q^*_A,q^*_M,q^*_B$ returned by the foot search originated from the two face extrema and face midpoint.
	For Burgers equation, $\bm g$ is quadratic in $q$ and $\bar{\bm\nu}$ is linear in $r$, hence, if $q^*$ is linear along the face, the integrand is a cubic polynomial and the Simpson rule is exact.
	Note again that the parabola \eqref{eq:parab} and the quadrature rule \eqref{eq:simpson} use the same three nodes, so the surface term and the swept region are consistent with each other.
	To conclude, we recall that in the linear case $\bm g\equiv0$ and $I_L$ is absent.
	
	\section{Advection-diffusion} \label{sec:advdiff}
	We now turn our attention to diffusion processes. In order to simplify the computation, and without loss of generality, we consider here a linear advective model. The extension to nonlinear advection can easily be obtained following the details reported in Section~\ref{ssec:spaceTimeFlux}. Starting from \eqref{eq:adv2d}, the mathematical model now writes
	\begin{equation}\label{eq:advdiff2d}
		\begin{cases}
			\pder{t}{q} + \ddiv (q\u) = \ddiv (\cdiff\ggrad q), & \text{for } \x,t \in \Rtwo \times (0,T],\\
			q(\x,0) = q_0(\x), & \text{for } \x \in \Rtwo,
		\end{cases}
	\end{equation}
	where $\cdiff\geq 0 $ is a constant diffusion coefficient. 
	Integration of \eqref{eq:advdiff2d} over the time interval $[\tn,\tnn]$ leads to
	\begin{eqnarray} \label{eq:advdiffSemidiscr}
		\int_{\tn}^{\tnn} \pder{t}{q} \,\intd t &=&  -\int_{\tn}^{\tnn}\ddiv\left(q\u-\cdiff\ggrad{q}\right)\,\intd t, \nonumber \\
		q(\x,\tnn)-q(\x,\tn)&=&- \ddiv\left(\int_{\tn}^{\tnn}{q\u \,\intd t}- \cdiff\int_{\tn}^{\tnn}{ \ggrad{q} \,\intd t}\right),
	\end{eqnarray}
	which does not involve any numerical approximation, yet. The subsequent integration over the cell $\cellc$ yields a conservative finite volume semi-discrete formulation which reads
	\begin{align}
		\qavgc^{n+1} &= \qavgc^n - \frac{1}{\cellcarea} \sum_{f\in\cellcfaces} \left( \int_{\tn}^{\tnn} \int_{f} q\u \cdot \facenormalc \, \intd l \intd t - \cdiff  \int_{\tn}^{\tnn} \int_{f} \ggrad{q} \cdot \facenormalc \, \intd l \intd t \right),\nonumber\\\label{eq:numSchemeGenericFacesDiff}
		&= \qavgc^n - \frac{1}{\cellcarea} \sum_{f\in\cellcfaces} \left( H_f -  \cdiff \int_{\tn}^{\tnn} \int_{f} \ggrad{q} \cdot \facenormalc \, \intd l \intd t \right),
	\end{align}
	where we used the definition \eqref{eq:Hflux} of $\Hflux$.
	
	Analogously to the purely advective case, in order to evaluate the space-time fluxes $H_f$ in \eqref{eq:numSchemeGenericFacesDiff} with a conservative semi-Lagrangian approach, the governing PDE \eqref{eq:advdiff2d} is integrated over the domain $\domainlag$ associated to the face $f\in\cellcfaces$ yielding
	\begin{equation}\label{eq:advdiffDomainLag}
		\int_{\domainlag}\pder{t}{q} + \ddiv (q\u)\,\intd V = \int_{\domainlag} \ddiv (\cdiff \ggrad q) \,\intd V.
	\end{equation}
	We now apply Gauss theorem to the left term of \eqref{eq:advdiffDomainLag}, as described in Section~\ref{ssec:spaceTimeFlux} for the linear case, to get
	\begin{equation}\label{eq:advdiffHflux}
		H_f = \lambda\int_{\Gamma_{\x}} q \,\intd A - \int_0^{\dt} \int_{\Gamma_{\y(s)}}\ddiv (\cdiff \ggrad q) \,\intd A \,\intd s, 
	\end{equation}
	where the Lagrangian space-time contribution $I_L$ is missing due to the linearity of the problem, and where the volume integral of the diffusive term has been split in space and time, making use of the backward time coordinate $s=\tnn-t$, implying the change of sign. In \eqref{eq:advdiffHflux}, $\Gamma_{\y(s)}$ denotes the projection, up to time $s$, of the Lagrangian space-time surface described by the backward tracing of the edge $f$. In particular, when $s=\dt$, $\Gamma_{\y(s)}$ corresponds to the swept region $\Gamma_{\x}$ at time $\tn$, while for $s=0$ it coincides with $f$ at time $\tnn$. Let us also recall that, in \eqref{eq:advdiffHflux}, $\lambda$ takes into account the sign of $\n_t$.
	
	We now introduce the abbreviation 
	\begin{equation}\label{eq:alpha}
		\bm\alpha(\x,t):=\ggrad q(\x,t),
	\end{equation}
	for the space derivative of $q$. Application of Gauss theorem to the space integral over $\Gamma_{\y(s)}$ in \eqref{eq:advdiffHflux} then leads to
	\begin{equation} \label{eq:advdiffHfluxGauss}
		H_f = \lambda\int_{\Gamma_{\x}} q \,\intd A  -\cdiff \int_0^{\dt} \int_{\partial\Gamma_{y(s)}} \bm\alpha(\x,s) \cdot \n_{\partial\Gamma_{\y(s)}} \,\intd l\intd s,
	\end{equation}
	where $\n_{\partial\Gamma_{\y(s)}}$ is the outward unit normal to $\partial\Gamma_{\y(s)}$, in the $\x$-plane at time $\tnn-s$.
	Substituting \eqref{eq:advdiffHfluxGauss} into \eqref{eq:numSchemeGenericFacesDiff} we get
	\begin{eqnarray}\label{eq:updateDiffTemp}
		\qavgc^{n+1}&=&\qavgc^{n}-\frac{1}{\cellcarea} \sum_{f\in\cellcfaces} \left( H_f - \cdiff \!\int_{\tn}^{\tnn} \int_f \bm\alpha \cdot \facenormalc \,\intd l \intd t \right) \nonumber \\
		&=&\qavgc^n-\frac{1}{\cellcarea} \sum_{f\in\cellcfaces} \left( \lambda\!\int_{\Gamma_{\x}} q \,\intd A  -\cdiff \!\int_0^{\dt} \int_{\partial\Gamma_{\y(s)}} \!\!\! \!\!\bm\alpha(\x,s) \cdot \n_{\partial\Gamma_{\y(s)}} \,\intd l\intd s + \cdiff  \int_0^{\dt} \int_f \bm\alpha \cdot \facenormalc \,\intd l \intd s \right),
	\end{eqnarray}
	where we have again used $t=\tnn-s$, for $s\in[0,\dt]$.
	
	Let us notice that $\partial\Gamma_{\y(s)}$ coincides with the union of four edges: the face $f$, the foot edge at time $\tnn-s$, $f(s)$, and the two lateral edges connecting them, given by the projections of the Lagrangian trajectories $\y_A(s)$ and $\y_B(s)$ onto the $\x$-plane at time $\tnn - s$. As already stated for the corner surfaces of $\domainlag$ is Section~\ref{sec:advection}, the contributions coming from the lateral edges cancel out in the conservative update \eqref{eq:updateDiffTemp}, due to telescopic summation of finite volume methods. Moreover, due to the signs, the two contributions of the diffusion term over the face $f$ simplify. Therefore, the update \eqref{eq:updateDiffTemp} becomes
	\begin{align}
		\qavgc^{n+1}&=\qavgc^{n}-\frac{1}{\cellcarea} \sum_{f\in\cellcfaces} \left( \lambda\int_{\Gamma_{\x}} q \,\intd A  -\cdiff \int_{0}^{\dt} \int_{f(s)} \alpha(\x,s) \cdot \n_{f(s)} \,\intd l\intd s\right), \nonumber \\
		&=\qavgc^{n}-\frac{1}{\cellcarea} \sum_{f\in\cellcfaces} \left( \Htflux  -\cdiff \int_{0}^{\dt} \int_{f(s)} \alpha(\x,s) \cdot \n_{f(s)} \,\intd l\intd s\right),
		\label{eq:updateDiff}
	\end{align} 
	where $\n_{f(s)}$ is the outward unit normal to $f(s)$, in the $\x$-plane and viewed from the surface $\Gamma_{\y(s)}$, which is still exact in the current form. Moreover, we have introduced the definition
	\begin{eqnarray}
		\Htflux := \lambda\int_{\Gamma_{\x}} q \,\intd A,
	\end{eqnarray}
	which takes into account the effective contribution of the advective flux term. On the other hand, \eqref{eq:updateDiff} states that the only contribution for the diffusive term comes from the Lagrangian edge $f(s)$. We define this contribution as
	\begin{equation}\label{eq:HdiffDef}
		\Hdiff \coloneqq - \cdiff \int_{0}^{\dt} \int_{f(s)} \bm\alpha(\x,s) \cdot \n_{f(s)} \,\intd l\intd s
	\end{equation}
	so that the final update reads
	\begin{equation}\label{eq:updateHandHdiff}
	\qavgc^{n+1} = \qavgc^n - \frac{1}{\cellcarea} \sum_{f\in\cellcfaces} \left( \Htflux + \Hdiff \right).	
	\end{equation}
	In the sequel, we show how the approximation of $\Hdiff$ leads to a fully-discrete semi-implicit scheme for diffusion that is a modified Crank--Nicolson scheme along the characteristics. 
	
	\subsection{Semi-implicit scheme}\label{ssec:semiImplDiff}
		
	The time integral of $\Hdiff$ in \eqref{eq:HdiffDef} is approximated with the trapezoidal rule to achieve second order of accuracy, so that we get
	\begin{align}
		\Hdiff &= -\frac{\cdiff\dt}{2}\left[\int_f \bm\alpha(\x,\tnn) \cdot \n_{f} \,\intd l + \int_{f_L} \bm\alpha(\x,\tn) \cdot \n_{f_L} \,\intd l \right] + \Ogrande(\dt^2)\label{eq:HdiffTrap}\\
		&= -\frac{\cdiff\dt}{2}\Big[\int_f \bm\alpha(\x,\tnn) \cdot \n_{f} \,\intd l
		+ \int_0^1 \bm\alpha\big(\bm \x_L(r),\tn\big)\cdot\bm\nu\big(\bm \x_L'(r)\big) \,\intd r \Big]+ \Ogrande(\dt^2),\label{eq:HdiffTrapParam}
	\end{align}
	where in \eqref{eq:HdiffTrapParam} we made use of the parametrization of the foot edge $f_L$ by $r\in[0,1]$, the same employed for $H_f$ in Section~\ref{ssec:spaceTimeFlux}. Equations (\ref{eq:HdiffTrap}-\ref{eq:HdiffTrapParam}) clearly separate the fully implicit contribution on the face $f$ at time $\tnn$, from the explicit one, which is computed at the foot edge $f_L$ at time $\tn$, along the same characteristics as for the advection. Without advection the foot edge coincides with the face and $\Hdiff$ is approximated by the classical Crank--Nicolson flux; with advection it is the modified Crank--Nicolson rule along the characteristics, which provides second order in time.
	
\begin{figure}[t]
		\centering
		\begin{tikzpicture}[
	line cap=round, line join=round,
	x=1.75cm, y=1.75cm,
	griglia/.style   = {blue!100, line width=1.5pt},  
	grigliaDashed/.style   = {blue!100, line width=2.0pt, dashed},         
	nodo/.style      = {circle, draw=blue!100, line width=0.9pt,
		fill=blue!100, minimum size=4pt, inner sep=0pt},
	rossa/.style     = {red!100, line width=1.0pt},
	rossaDashed/.style     = {red!100, line width=1.0pt, dashed},
	nodoR/.style     = {circle, draw=red!100, line width=0.9pt,
		fill=red!100, minimum size=4pt, inner sep=0pt},
	nodoRempty/.style     = {circle, draw=red!100, line width=0.9pt, minimum size=4pt, inner sep=0pt},
	nodoBempty/.style     = {circle, draw=blue!100, line width=0.9pt, minimum size=4pt, inner sep=0pt},
	freccia/.style   = {-{Latex[length=2.6mm,width=2.2mm]}, line width=0.7pt},
	etichetta/.style = {font=\large},
	]

	\fill[red!35]  (0.5,0.5) rectangle (1.5,1.5);
	\fill[gray!35]  (2,0) rectangle (3,3);
	\fill[pattern=north east lines, pattern color=red!70!black] (1.5,1.5) rectangle (2.5,2.5);

	\foreach \x in {0,1,2} \draw[griglia] (\x,0) -- (\x,3);
	\foreach \y in {0,1,2,3} \draw[griglia] (0,\y) -- (2,\y);
	\foreach \x in {3} \draw[grigliaDashed] (\x,0) -- (\x,3);
	\foreach \y in {0,1,2,3} \draw[grigliaDashed] (2,\y) -- (3,\y);

	\foreach \x in {0.5,1.5} \foreach \y in {0.5,1.5,2.5}
	\node[nodo] at (\x,\y) {};
	
	\foreach \x in {2.5} \foreach \y in {0.5,1.5,2.5}
	\node[nodoBempty] at (\x,\y) {};

	\foreach \x in {0,1,2} \foreach \y in {0,1,2,3}
	\node[nodoR] at (\x,\y) {};
	
	\foreach \x in {3} \foreach \y in {0,1,2,3}
	\node[nodoRempty] at (\x,\y) {};

	\node[etichetta, inner sep=1pt] at (0.28,1.8) {NW};
	\node[etichetta, inner sep=1pt] at (1.23,1.8) {NE};
	\node[etichetta, inner sep=1pt] at (0.28,0.18) {SW};
	\node[etichetta, inner sep=1pt] at (1.23,0.18) {SE};
	\node[etichetta, inner sep=1pt] at (1.2,1.12) {$\x_p$};
	\node[etichetta, inner sep=1pt] at (2.2,2.12) {$\x_{p'}$};
	\node[etichetta, inner sep=1pt] at (2.7,2.7) {$\bar{q}_{\text{bc}}$};
	\node[etichetta, inner sep=1pt] at (2.7,1.3) {$\bar{q}_{\text{bc}}$};
	
\end{tikzpicture}
		\caption{Vertex gradient \eqref{eq:G} at an interior vertex $p$ (dual cell, red) and at a boundary vertex $p'$ (dual cell, dashed red), where the missing cells, in the gray area, are ghost cells carrying the boundary state at their barycentres (blue circles).}
		\label{fig:corner}
	\end{figure}
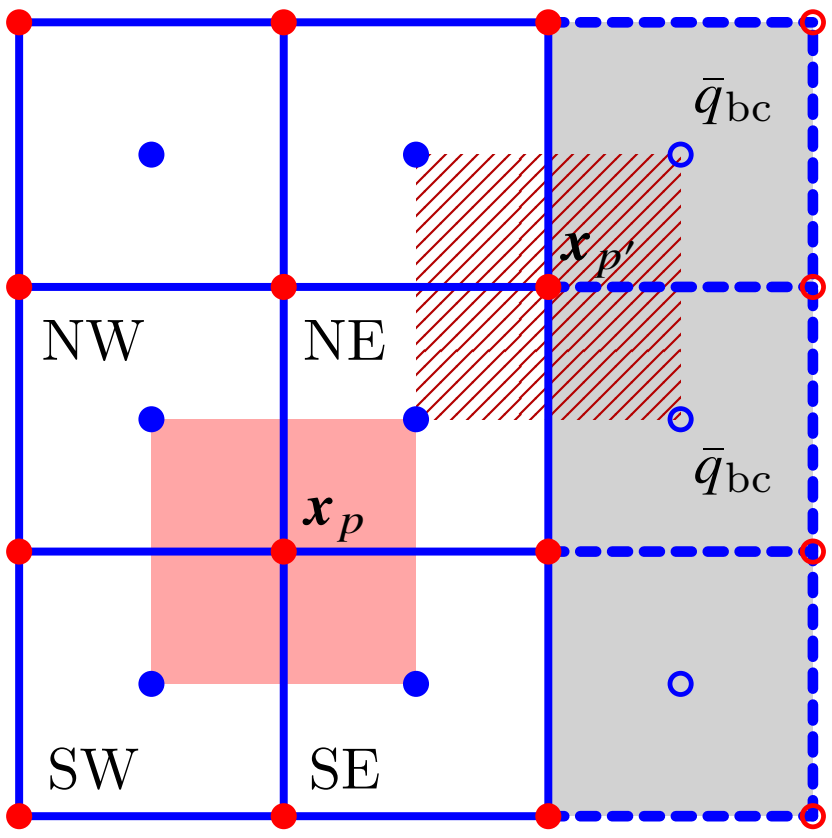

	Both terms in \eqref{eq:HdiffTrapParam} need to compute gradients $\bm\alpha$ at the mesh vertices according to the definition \eqref{eq:alpha}. To this aim, we define the cell-to-vertex gradient operator $\gradvertoperatorp$ as proposed in \cite{DumbThomTavBosch26}:
	\begin{equation}
		\label{eq:G}
		\gradvertoperatorp = -\frac{1}{|\cell_p|}\sum_{c\in\mathcal{N}(p)}\qavgc^n\n_{pc},
	\end{equation}
	where $\cell_p$ is the dual cell associated to vertex $p$, as defined in Section~\ref{ssec:notMeshSemidiscr}, and $\n_{pc}$ is the corner normal of each subcell $\cellpc$.
	In particular, on a uniform Cartesian mesh, considering the cells SW, SE, NW, NE around $p$, see Figure~\ref{fig:corner}, we can exploit the structure of the mesh to simply get
	\begin{equation}
		\gradvertoperatorp = \left( \frac{\bar{q}^n_{NE}+\bar{q}^n_{SE}-\bar{q}^n_{NW}-\bar{q}^n_{SW}}{2\dx}, \frac{\bar{q}^n_{NE}+\bar{q}^n_{NW}-\bar{q}^n_{SE}-\bar{q}^n_{SW}}{2\dy}\right).
		\label{eqn.Gp}
	\end{equation}

	Similarly, the vertex-to-cell divergence $\divcelloperatorc$ integrates the normal component of a vertex field over the four faces of a cell, with the trapezoidal rule on each face (exact for the bilinear interpolation of the vertex values along the face).
	On a uniform Cartesian mesh, summation by parts gives
	\begin{equation}
		\divcelloperatorc=-\gradvertoperatorp^{\mathsf T}.
		\label{eqn.Dc}
	\end{equation}
	
	Using \eqref{eq:HdiffTrapParam} in \eqref{eq:updateHandHdiff} yields a linear system for the unknowns $\qavgc^{n+1}$:
	\begin{equation}\label{eqn.linsys_diff}
		\qavgc^{n+1} - \frac{1}{\cellcarea} \sum_{f\in\cellcfaces} \frac{\cdiff\dt}{2} \int_f \bm\alpha(\x,\tnn) \cdot \n_{f} \,\intd l
		  = \bar{b}_c^n,
	\end{equation}
	where the known right hand side is given by
	\begin{equation}\label{eqn.linsys_b}
		\bar{b}_c^n = \qavgc^n - \frac{1}{\cellcarea} \sum_{f\in\cellcfaces} \left( \Htflux - \frac{\cdiff\dt}{2} \int_0^1 \bm\alpha\big(\bm \x_L(r),\tn\big)\cdot\bm\nu\big(\bm \x_L'(r)\big) \,\intd r  \right).	
	\end{equation}
	The integral along the foot edge in \eqref{eqn.linsys_b} is computed with the Simpson rule on the three feet, that is
	\begin{equation}
		\int_0^1 \bm\alpha\big(\bm \x_L(r),\tn\big)\cdot\bm\nu\big(\bm \x_L'(r)\big) \,\intd r \approx \frac16\Big[\bm\alpha^n(A_L)\cdot\bm\nu(\bm y'(0)) + 4\,\bm\alpha^n(M_L)\cdot\bm\nu(\bm y'(\tfrac12)) + \bm\alpha^n(B_L)\cdot\bm\nu(\bm y'(1))\Big],
	\end{equation}
	where in the linear case $M_L$ is the midpoint of the chord and $\bm y'\equiv B_L-A_L$. The above expression needs the gradient of $q^n$, namely $\bm\alpha^n$, at an arbitrary point inside a cell: it is evaluated by means of a bilinear interpolation of the vertex gradients of that cell, hence making the resulting field continuous.
	
	Applying Gauss theorem on the left hand side of \eqref{eqn.linsys_diff}, and using the gradient \eqref{eqn.Gp} and divergence \eqref{eqn.Dc} operators, the linear system can be compactly written as
	\begin{equation}
		\label{eq:cg}
		\Qavg^{n+1} - \frac{\cdiff\dt}{2} \divop \left( \gradop \left( \Qavg^{n+1}\right) \right) = \bar{B}^n,
	\end{equation}
	with $\bar{B}^n=\{ \bar{b}^n_c\}$.
	
	\begin{proposition}
		The matrix of \eqref{eq:cg} is symmetric and positive definite, with eigenvalues $\ge1$.
	\end{proposition}
	\begin{proof}
		To identify the system matrix, let us rewrite the linear system as
		\begin{equation}
			\label{eq:cg2}
			\Big(\mathbb{I} - \frac{\cdiff\dt}{2} DG\Big) \, \Qavg^{n+1} = \bar{B}^n
			\quad\Longleftrightarrow\quad
			\Big(\mathbb{I}+\frac{\cdiff\dt}{2}G^{\mathsf T}G\Big)\Qavg^{n+1}=\bar{B}^n,
		\end{equation}
		where $\mathbb{I}$ denotes the identity matrix and $DG$ is the matrix corresponding to the cell divergence operator applied to the vertex gradient operator in \eqref{eq:cg}. Then, we have
		$\x^{\mathsf T}(\mathbb{I}+\frac{\cdiff\dt}2G^{\mathsf T}G)\x = \|\x\|^2+\frac{\cdiff\dt}2\|G\x\|^2\ge\|\x\|^2$.
	\end{proof}

	The linear system \eqref{eq:cg} can then be solved relying on an efficient matrix-free conjugate gradient method with stopping tolerance $10^{-14}$ on the residual.
	
	\begin{remark} On a uniform mesh with $\dx=\dy=h$, a direct computation of the diffusion matrix gives
		\[
		(DG\bar{q})_{i,j} = \frac{1}{2h^2}\big(\bar{q}_{i+1,j+1}+\bar{q}_{i+1,j-1}+\bar{q}_{i-1,j+1}+\bar{q}_{i-1,j-1}-4\bar{q}_{i,j}\big),
		\]
		that is the second order five-point Laplacian on the diagonal neighbours, with spacing $\sqrt2h$.
	\end{remark}

\section{Numerical results}\label{sec:numTests}

In this Section the $\SCOUT$ scheme is assessed on a set of two-dimensional problems for the linear advection-diffusion equations and the nonlinear inviscid and viscous Burgers equation. The computational domain $\domain=[x_L,x_R]\times[y_L,y_R]$ is discretized with a Catesian mesh of $N_c=N_x\times N_y$ cells of size $\Delta x=(x_R-x_L)/N_x$ and $\Delta y=(y_R-y_L)/N_y$. 

\paragraph{Time step.}
The scheme is not subject to a CFL stability restriction, and the time step is chosen only on the basis of the advective speeds.
At each time step we compute the absolute value of the largest characteristic speed of the solution $q^n$,
\begin{equation}
	\label{eq:lmax2D}
	\lambda_{\max}^n = \max_{c}\,\big| \F'(q_c^n)\big|,
\end{equation}
i.e.\ $|\u(\x_c)|$ for linear transport and $|\F'(q_c^n)|$ for the Burgers equation, and we set
\begin{equation}
	\label{eq:dt2D}
	\dt^n = \frac{\CFL\,\min(\dd x,\dd y)}{d\,\lambda_{\max}^n},\qquad d = 2,
\end{equation}
where the Courant number $\CFL$ is a user parameter. In our test, we set $\CFL=5$ or $\CFL=10$. The diffusive terms are treated implicitly and therefore they do not enter \eqref{eq:dt2D}.

\paragraph{Boundary conditions.}
In our approach, Dirichlet boundary conditions are always used.
They are imposed through a boundary state $q_{\rm bc}(\x,t)$ prescribed in the whole region outside $\Omega$. Whenever available, we use the time-dependent exact solution $q_{\rm ex}(\x,t)$ of the problem, otherwise we copy the internal state. It is evaluated at time $t^n$ wherever the scheme needs the solution outside $\Omega$ at the beginning of the time step, that is on the parts of the swept regions that fall outside the domain, at the feet of the characteristics located outside the domain, and in the ghost cells used for the vertex gradients of the explicit diffusive flux. Instead, it is evaluated at time $t^{n+1}$ in the ghost cells of the implicit diffusive step, where it contributes to the right-hand side of the linear system.

\paragraph{Errors.}
The error is measured at the final time in the discrete $L^1$ norm, hence computing
\begin{equation}
	\label{eq:L1err2D}
	\L^1\text{-err} = \sum_{c=1}^{N_c} \big|\bar{q}_c^{N_T} - q_{\rm ex}(\x_c,T)\big|\,\Delta x\,\Delta y,
\end{equation}
where $q_{\rm ex}$ is the exact solution and it is evaluated at the centroid of $\cellc$, which is enough to assess second order of accuracy.

\paragraph{Rotated one-dimensional solutions.}
Three tests (Section~\ref{sec:test2D-VB}-\ref{sec:test2D-TWB}) are one-dimensional solutions rotated by $45^\circ$ with respect to the mesh: they depend only on
\begin{equation}
	\xi = \frac{x+y}{\sqrt2},
\end{equation}
so that the fronts are aligned with the diagonal of the cells, which is the most demanding direction for a scheme on a Cartesian mesh.
For the two-dimensional Burgers equation
\begin{equation}
	\label{eq:Burgers2D}
	\partial_t q + \partial_x\Big(\frac{q^2}{2}\Big) + \partial_y\Big(\frac{q^2}{2}\Big) = \mu\,\Delta q,
\end{equation}
whose characteristic speed is $\F'(q)=(q,q)$, a solution $q=q(\xi,t)$ satisfies $\partial_t q+\sqrt2\,q\,\partial_\xi q=\mu\,\partial_{\xi\xi}q$; hence $h=\sqrt2\,q$ solves the one-dimensional viscous Burgers equation $\partial_t h + h\,\partial_\xi h = \mu\,\partial_{\xi\xi}h$.

\subsection{Rigid body rotation of a Gaussian profile}
\label{sec:test2D-RBR}
\begin{figure}[!htbp]
	\begin{center}
		\begin{tabular}{cc} 
			\includegraphics[width=0.5\textwidth]{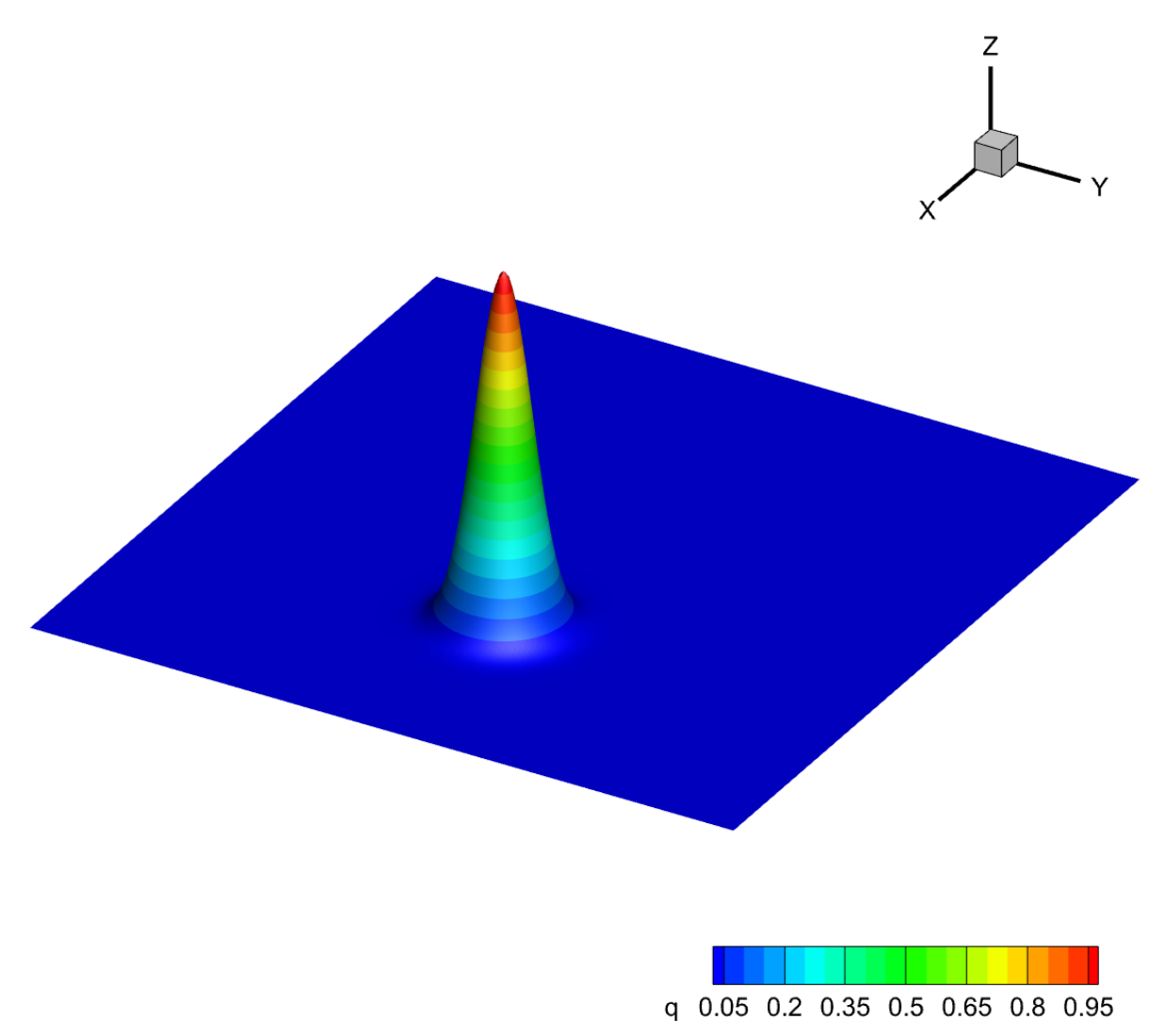} & 
			\includegraphics[width=0.5\textwidth]{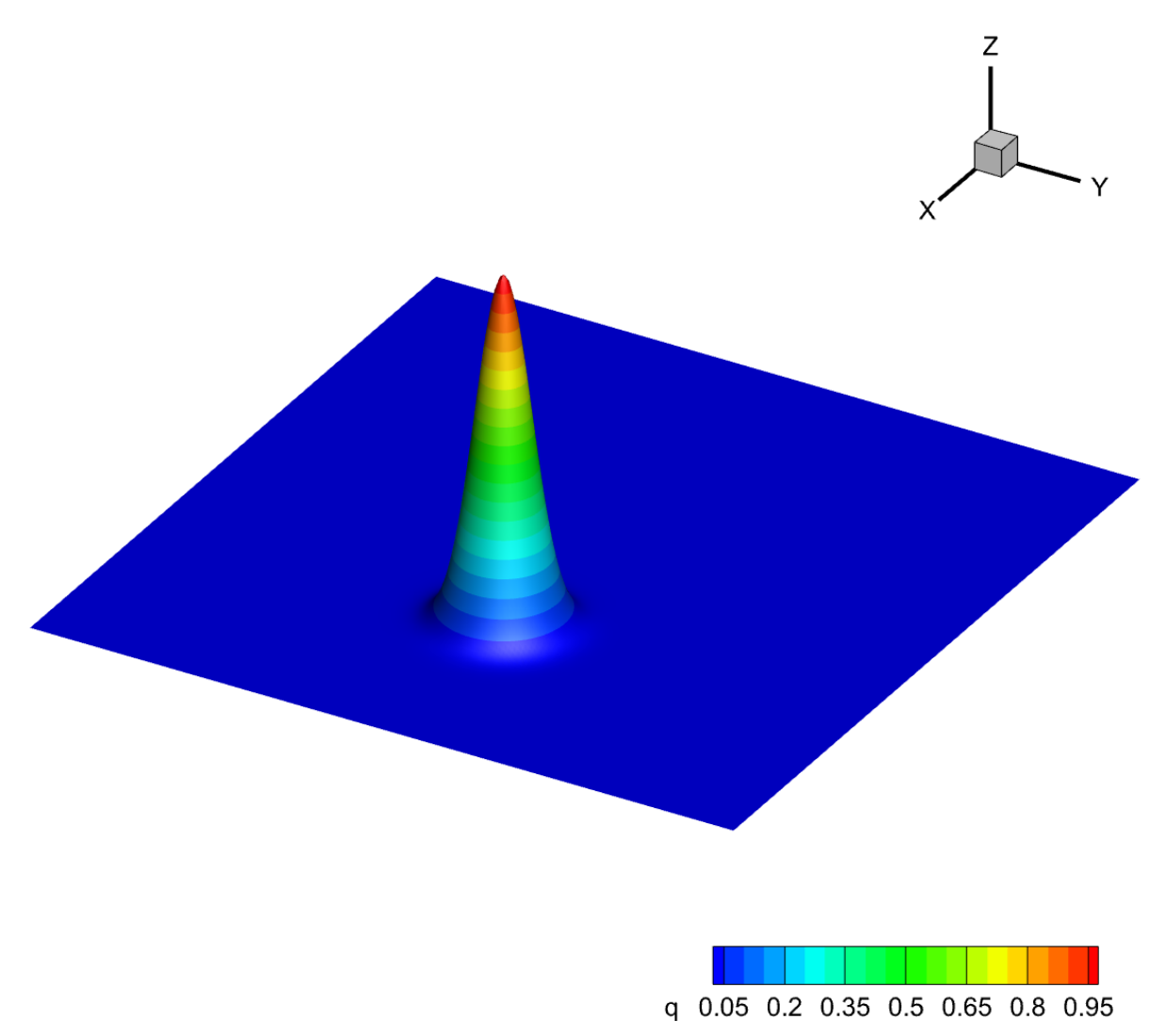}  
		\end{tabular} 
		\caption{Rigid body rotation of a Gaussian profile on a grid composed of $N_x \times N_y = 200 \times 200$: numerical solution at time $t=0$ (left) and $t=T$ (right) with $\CFL=10$.}
		\label{fig:Silvia_rotation}
	\end{center}
\end{figure}

We solve the linear transport equation
\begin{equation}
	\partial_t q + \nabla\cdot(q\,\u) = 0,\qquad \u(x,y) = 2\pi\,(-y,\;x),
\end{equation}
on the computational domain $\Omega=[-1,1]^2$: the velocity field is a counter-clockwise rigid rotation around the origin with period equal to $1$.
The initial condition is the Gaussian profile
\begin{equation}
	q_0(x,y) = \exp\Big(-\frac{(x-x_c)^2+y^2}{\delta^2}\Big),\qquad x_c = 0.4,\quad \delta = 0.1,
\end{equation}
and the exact solution is the rotated profile $q(\x,t) = q_0\big(R(-2\pi t)\,\x\big)$, where $R(\theta)$ is the rotation matrix of angle $\theta$.
The final time is $T=1$, i.e.\ one full revolution, after which the exact solution coincides with the initial condition.
The trajectories are curved, so this test assesses the accuracy of the backward tracking of the characteristics in a variable velocity field.
The results are reported in Table~\ref{tab:test2D-RBR} confirming the expected second order of accuracy. Figure \ref{fig:Silvia_rotation} depicts the numerical solution at the initial and final time of the simulation.

\begin{table}[!h]
	\centering
	\begin{tabular}{c|c|c|c|c}
		\multirow{2}{*}{$N_x$} & \multicolumn{2}{c|}{$\CFL=5$} & \multicolumn{2}{c}{$\CFL=10$} \\
		 & $\L^1$-err & $\L^1$-ord & $\L^1$-err & $\L^1$-ord \\ \hline
		$50$ & $2.92e-02$ & - & $1.66e-02$ & - \\ \hline
		$100$ & $6.92e-03$ & $2.08$ & $3.15e-03$ & $2.40$ \\ \hline
		$200$ & $1.17e-03$ & $2.56$ & $5.00e-04$ & $2.65$ \\ \hline
		$400$ & $2.16e-04$ & $2.44$ & $9.15e-05$ & $2.45$ 
	\end{tabular}
	\caption{Rigid body rotation of a Gaussian profile: errors and accuracy of the $\SCOUT$ scheme at $T=1$ (one revolution) with $\CFL=5$ and $\CFL=10$.}
	\label{tab:test2D-RBR}
\end{table}

\subsection{Inviscid Burgers equation with a Gaussian bump}
\label{sec:test2D-GB}
We solve the inviscid Burgers equation \eqref{eq:Burgers2D} with $\cdiff=0$ on $\domain=[-1,1]^2$, with the initial condition
\begin{equation}
	q_0(x,y) = A\,\exp\Big(-\frac{x^2+y^2}{2\sigma^2}\Big),\qquad A = 0.5,\quad \sigma = 0.2 .
\end{equation}
Since $q$ is constant along the straight characteristics $\x = \x_0 + q_0(\x_0)\,(1,1)\,t$, the exact solution is given implicitly by
\begin{equation}
	q(\x,t) = q_0\big(\x - q(\x,t)\,(1,1)\,t\big),
\end{equation}
which is solved pointwise with Newton method.
The profile steepens on its front along the direction $(1,1)$ and the characteristics first cross at
\begin{equation}
	t^* = \frac{1}{\sqrt2\,\max_\xi\big(-\partial_\xi q_0\big)} = \frac{\sigma\,e^{1/2}}{\sqrt2\,A}.
\end{equation}
We stop the simulation at $T=0.2$, when the solution is still smooth. This test assesses the nonlinear part of the scheme: the foot of the characteristics, the parabolic foot edge and the integral over the characteristic surface, which does not vanish for a nonlinear flux.
The results are reported in Table~\ref{tab:test2D-GB}, showing that the formal second order of accuracy is reached.

\begin{table}[!h]
	\centering
	\begin{tabular}{c|c|c|c|c}
		\multirow{2}{*}{$N_x$} & \multicolumn{2}{c|}{$\CFL=5$} & \multicolumn{2}{c}{$\CFL=10$} \\
		& $\L^1$-err & $\L^1$-ord & $\L^1$-err & $\L^1$-ord \\ \hline
		$50$ & $1.14e-04$ & - & $9.30e-05$ & - \\ \hline
		$100$ & $2.50e-05$ & $2.19$ & $2.34e-05$ & $1.99$ \\ \hline
		$200$ & $6.14e-06$ & $2.02$ & $5.73e-06$ & $2.03$ \\ \hline
		$400$ & $1.52e-06$ & $2.02$ & $1.43e-06$ & $2.01$ 
	\end{tabular}
	\caption{Inviscid Burgers equation with a Gaussian bump: errors and accuracy of the $\SCOUT$ scheme at $T=0.2$ with $\CFL=5$ and $\CFL=10$.}
	\label{tab:test2D-GB}
\end{table}

\begin{figure}[!htbp]
	\begin{center}
		\begin{tabular}{cc} 
			\includegraphics[width=0.5\textwidth]{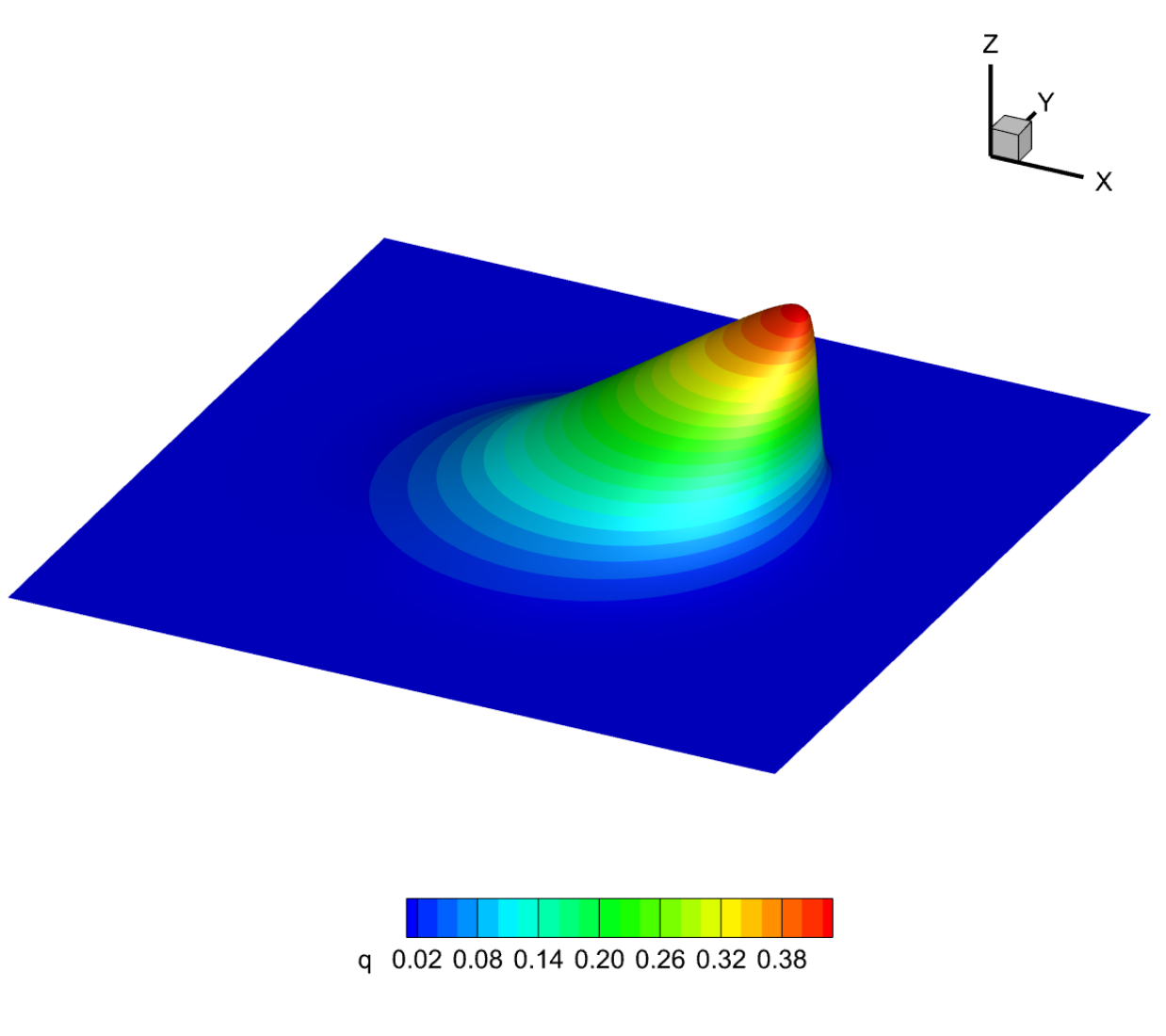} & 
			\includegraphics[width=0.5\textwidth]{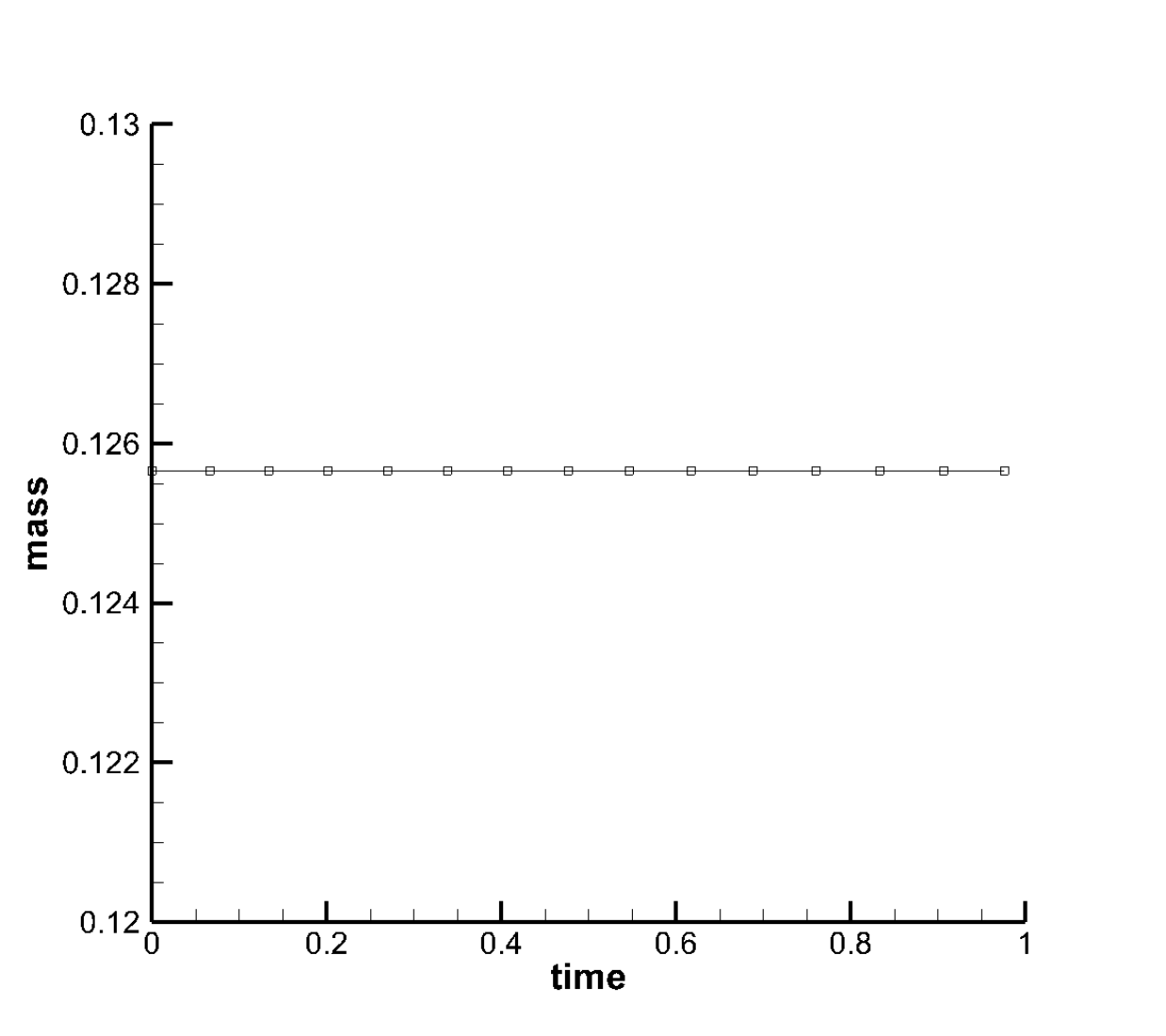}  
		\end{tabular} 
		\caption{Burgers equation with a Gaussian bump on a grid composed of $N_x \times N_y = 200 \times 200$ with $\CFL=10$: numerical solution at time $t=1$ (left) and time evolution of the total mass (right).}
		\label{fig:Gauss_bump_shock}
	\end{center}
\end{figure}

The same test is also run on a grid composed of $N_c = 200 \times 200$ cells until time $T=1$, so that the shock front forms. To limit the solution we use an artificial viscosity coefficient of $\cdiff=2e-03$ and we solve the viscous Burgers equation with $\CFL=10$. Figure \ref{fig:Gauss_bump_shock} depicts the numerical solution, which remains stable and monotone, as well as the time evolution of the total mass, that remains perfectly conserved.

\subsection{Viscous Burgers equation: Cole-Hopf solution}
\label{sec:test2D-VB}
\begin{figure}[!htbp]
	\begin{center}
		\begin{tabular}{cc} 
			\includegraphics[width=0.5\textwidth]{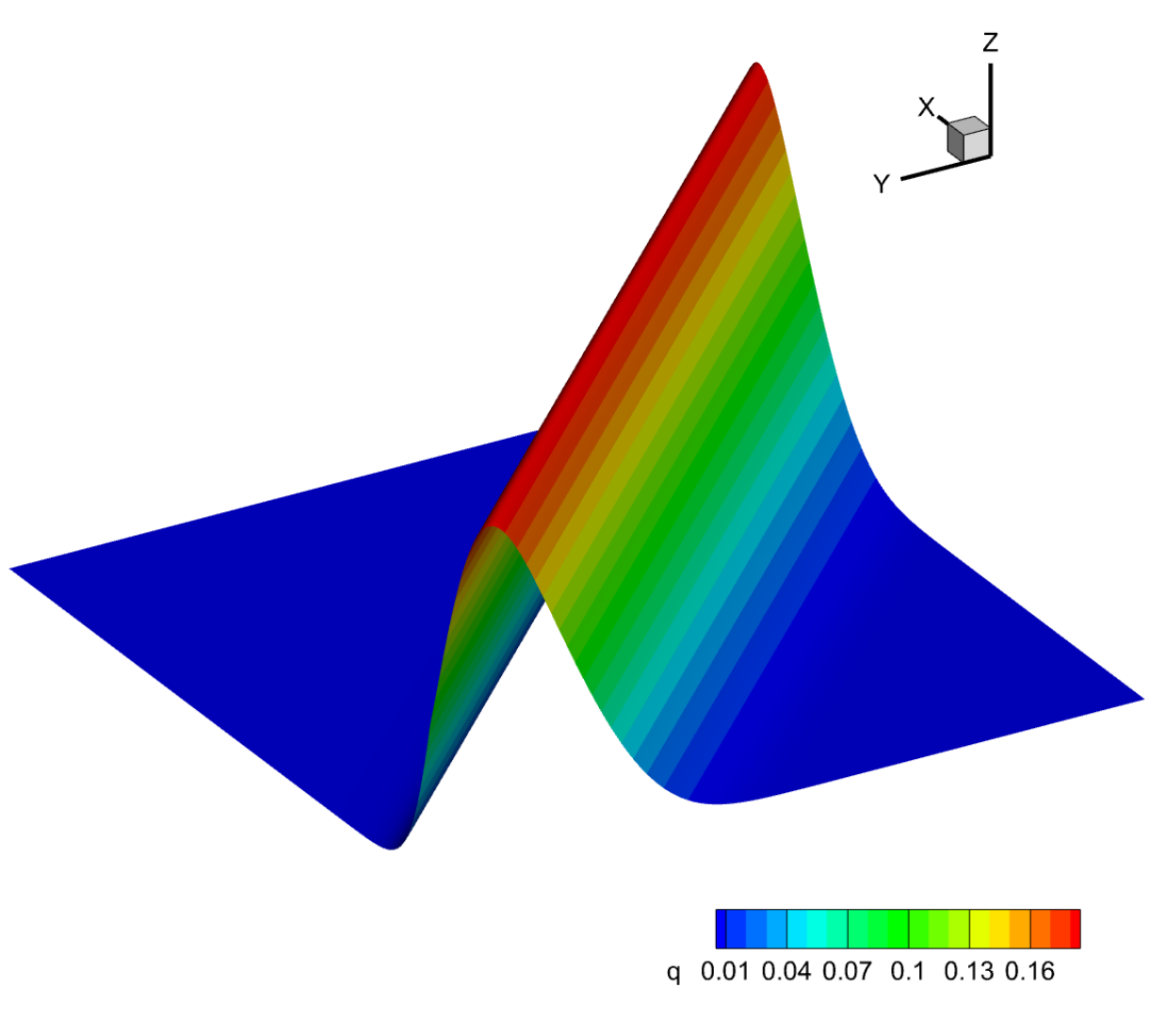} & 
			\includegraphics[width=0.5\textwidth]{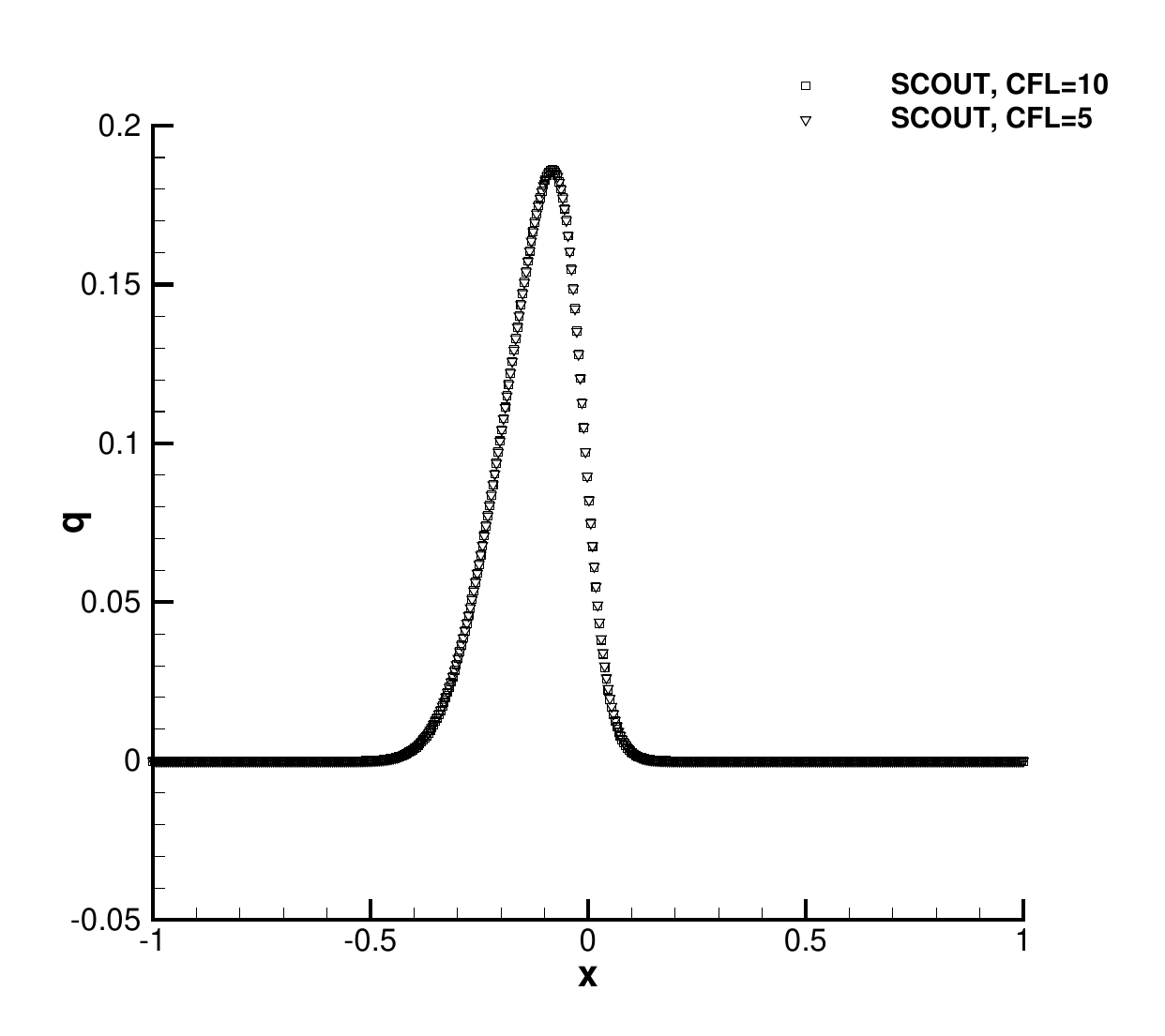}  
		\end{tabular} 
		\caption{Viscous Burgers equation, Cole-Hopf solution ($\mu=10^{-1}$) on a grid composed of $N_x \times N_y = 200 \times 200$: numerical solution at time $t=T$ with $\CFL=10$ (left) and one-dimensional cut along the line $x=y$ at $t=T$ with $\CFL=5$ and $\CFL=10$ (right).}
		\label{fig:Cole_Hopf}
	\end{center}
\end{figure}

We solve the viscous Burgers equation \eqref{eq:Burgers2D} with $\cdiff=10^{-1}$ on $\domain=[-1,1]^2$.
An exact solution depending only on $\xi$ is obtained from the Cole-Hopf transformation $h=-2\cdiff\,\partial_\xi\phi/\phi$ of the solution
\begin{equation}
	\phi(\xi,t) = 1 + \varepsilon\,\mathrm{erfc}(z),\qquad z = \frac{\xi-\xi_0}{\sqrt{4\mu\tau}},\qquad \tau = t + t_0,
\end{equation}
of the heat equation $\partial_t\phi=\mu\,\partial_{\xi\xi}\phi$, which gives, with $q=h/\sqrt2$,
\begin{equation}\label{eq:viscBurgColeHopf}
	q(x,y,t) = \frac{1}{\sqrt2}\;2\sqrt{\frac{\mu}{\pi\tau}}\;\frac{\varepsilon\,e^{-z^2}}{1+\varepsilon\,\mathrm{erfc}(z)},
	\qquad \varepsilon = 30,\quad \xi_0 = -0.3,\quad t_0 = 0.5 .
\end{equation}
The solution \eqref{eq:viscBurgColeHopf} is a positive hump which travels along the diagonal, steepens on its front and decays by diffusion. The initial condition is $q(x,y,0)$, the final time is $T=0.2$ and we set $\cdiff=10^{-1}$.
This test assesses the coupling of the nonlinear advection with the semi-Lagrangian Crank-Nicolson treatment of the diffusion.
The results are reported in Table~\ref{tab:test2D-VB} and second order of accuracy is observed. Figure \ref{fig:Cole_Hopf} shows the numerical solution at the final time of the simulation as well as a one-dimensional cut along the diagonal of the domain of the numerical solution computed with $\CFL=5$ and $\CFL=10$.

\begin{table}[!h]
	\centering
	\begin{tabular}{c|c|c|c|c}
		\multirow{2}{*}{$N_x$} & \multicolumn{2}{c|}{$\CFL=5$} & \multicolumn{2}{c}{$\CFL=10$} \\
		& $\L^1$-err & $\L^1$-ord & $\L^1$-err & $\L^1$-ord \\ \hline
		$50$ & $9.35e-04$ & - & $3.49e-03$ & - \\ \hline
		$100$ & $2.17e-04$ & $2.11$ & $8.05e-04$ & $2.12$ \\ \hline
		$200$ & $5.25e-05$ & $2.04$ & $1.78e-04$ & $2.18$ \\ \hline
		$400$ & $1.30e-05$ & $2.02$ & $4.27e-05$ & $2.06$ 
	\end{tabular}
	\caption{Viscous Burgers equation, Cole-Hopf solution ($\mu=10^{-1}$): errors and accuracy of the $\SCOUT$ scheme at $T=0.2$ with $\CFL=5$ and $\CFL=10$.}
	\label{tab:test2D-VB}
\end{table}

\subsection{Rotated advection-diffusion front}
\label{sec:test2D-TWAD}
This is the two-dimensional version of Test~8 in \cite{scout1d2026}, rotated by $45^\circ$.
We solve the linear advection-diffusion equation
\begin{equation}
	\partial_t q + \nabla\cdot(q\,\u) = \cdiff\,\Delta q,\qquad \u = \frac{\bar u}{\sqrt2}\,(1,\;1),
\end{equation}
with $\bar u=1$ and $\cdiff=10^{-2}$, on $\domain=[-3,3]^2$.
The exact solution is the diffused step travelling along the diagonal with speed $\bar u$,
\begin{equation}
	q(\x,t) = \frac12 - \frac12\,\mathrm{erf}\Big(\frac{\xi-\xi_0-\bar u\,\tau}{\sqrt{4\cdiff\tau}}\Big),
	\qquad \xi_0 = -0.5,\quad \tau = t + 0.1,
\end{equation}
where the time shift $0.1$ gives a smooth initial condition $q(\x,0)$.
The front crosses the boundary of the domain, where the exact solution takes the values $0$ and $1$ on the two sides, so this test also assesses the Dirichlet boundary conditions.
The final time is $T=1$.
The results are reported in Table~\ref{tab:test2D-TWAD}, showing second order of accuracy.

\begin{table}[!h]
	\centering
		\begin{tabular}{c|c|c|c|c}
		\multirow{2}{*}{$N_x$} & \multicolumn{2}{c|}{$\CFL=5$} & \multicolumn{2}{c}{$\CFL=10$} \\
		& $\L^1$-err & $\L^1$-ord & $\L^1$-err & $\L^1$-ord \\ \hline
		$50$ & $5.84e-02$ & - & $6.11e-02$ & - \\ \hline
		$100$ & $1.93e-02$ & $1.60$ & $1.96e-02$ & $1.64$ \\ \hline
		$200$ & $5.21e-03$ & $1.89$ & $5.19e-03$ & $1.92$ \\ \hline
		$400$ & $1.36e-03$ & $1.94$ & $1.33e-03$ & $1.96$ 
	\end{tabular}
	\caption{Rotated advection--diffusion front ($\cdiff=10^{-2}$): errors and accuracy of the $\SCOUT$ scheme at $T=1$ with $\CFL=5$ and $\CFL=10$.}
	\label{tab:test2D-TWAD}
\end{table}

\subsection{Rotated viscous Burgers travelling wave}
\label{sec:test2D-TWB}
This is the two-dimensional version of Test~9 in \cite{scout1d2026}, rotated by $45^\circ$.
We solve the viscous Burgers equation \eqref{eq:Burgers2D} with $\cdiff=10^{-2}$ on $\domain=[-2,2]^2$.
The exact solution is the viscous shock profile connecting the states $h_L>h_R$ of $h=\sqrt2\,q$, travelling along the diagonal with the Rankine-Hugoniot speed $s$:
\begin{equation}
	q(\x,t) = \frac{1}{\sqrt2}\,w(\xi - s\,\tau),\qquad
	w(y) = h_R + \frac{h_L-h_R}{2}\Big(1-\tanh\frac{(h_L-h_R)\,y}{4\cdiff}\Big),\qquad
	s = \frac{h_L+h_R}{2},
\end{equation}
with $h_L=1$, $h_R=0.5$ and $\tau=t+0.01$.
The profile has the same speed and thickness in the direction $\xi$ as in the one-dimensional Test~9, and it enters and leaves the domain through its boundary.
The final time is $T=1$.
The results are reported in Table~\ref{tab:test2D-TWB}, where second order of accuracy is achieved.

\begin{table}[!h]
	\centering
	\begin{tabular}{c|c|c|c|c}
		\multirow{2}{*}{$N_x$} & \multicolumn{2}{c|}{$\CFL=5$} & \multicolumn{2}{c}{$\CFL=10$} \\
		& $\L^1$-err & $\L^1$-ord & $\L^1$-err & $\L^1$-ord \\ \hline
		$50$ & $6.30e-03$ & - & $1.79e-02$ & - \\ \hline
		$100$ & $3.15e-03$ & $1.00$ & $4.19e-03$ & $2.10$ \\ \hline
		$200$ & $8.23e-04$ & $1.94$ & $1.03e-03$ & $2.02$ \\ \hline
		$400$ & $2.11e-04$ & $1.96$ & $2.65e-04$ & $1.96$ 
	\end{tabular}
	\caption{Rotated viscous Burgers travelling wave ($\cdiff=10^{-2}$): errors and accuracy of the $\SCOUT$ scheme at $T=1$ with $\CFL=5$ and $\CFL=10$.}
	\label{tab:test2D-TWB}
\end{table}

\subsection{Swirling deformation flow}
\label{sec:test2D-SDF}
\begin{figure}[!htbp]
	\begin{center}
		\begin{tabular}{cc} 
			\includegraphics[width=0.5\textwidth]{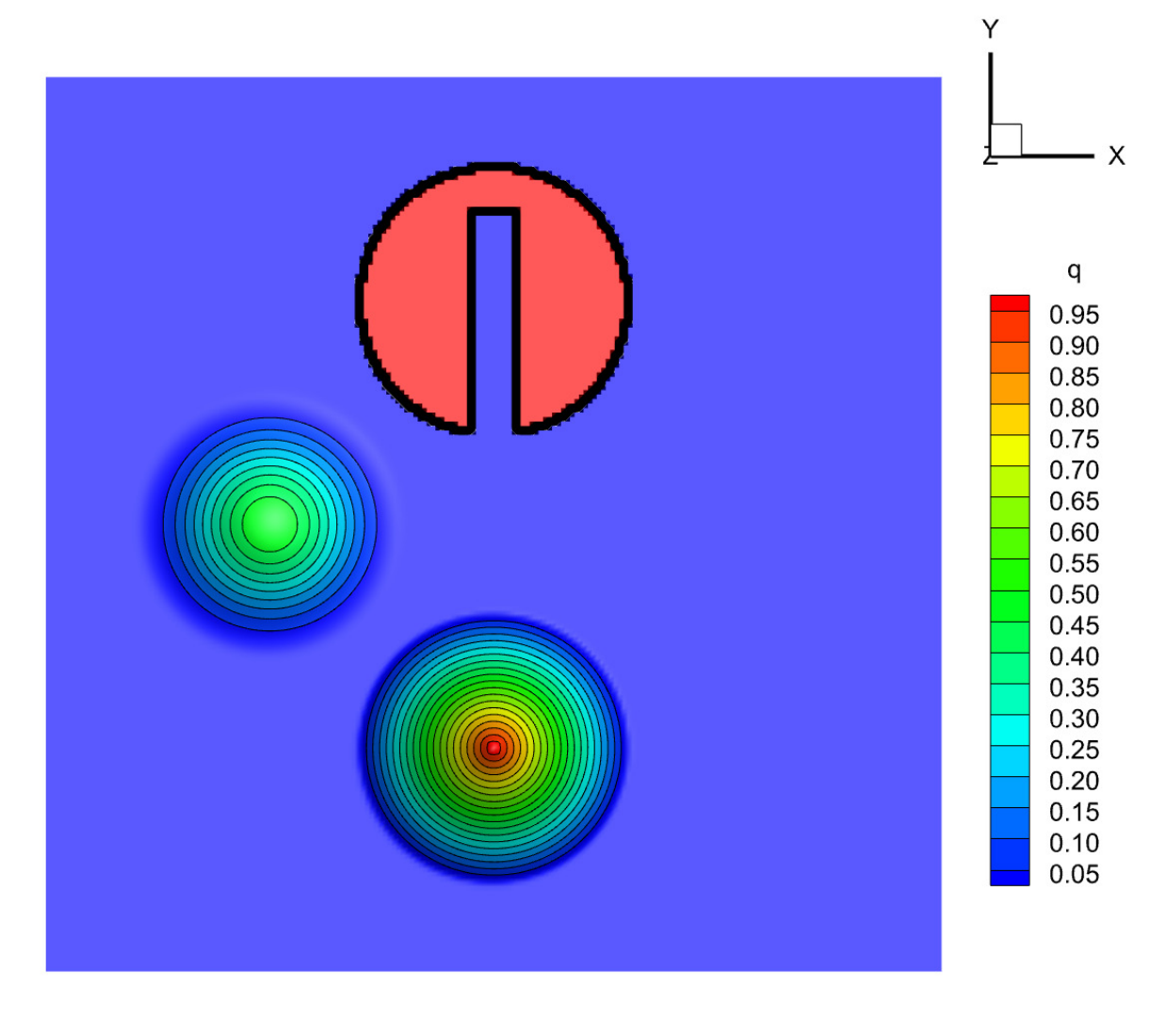} & 
			\includegraphics[width=0.5\textwidth]{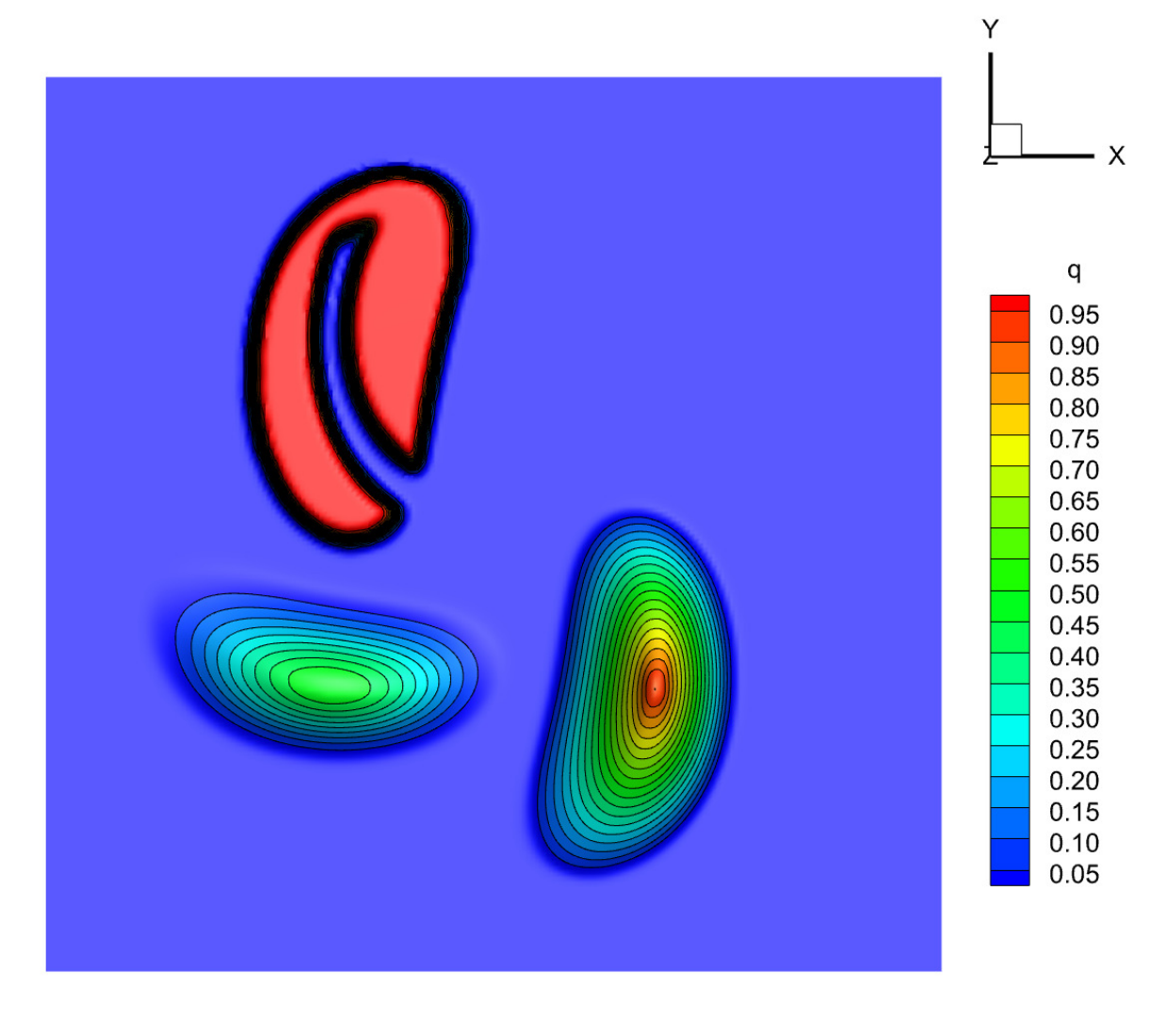}  \\
			\includegraphics[width=0.5\textwidth]{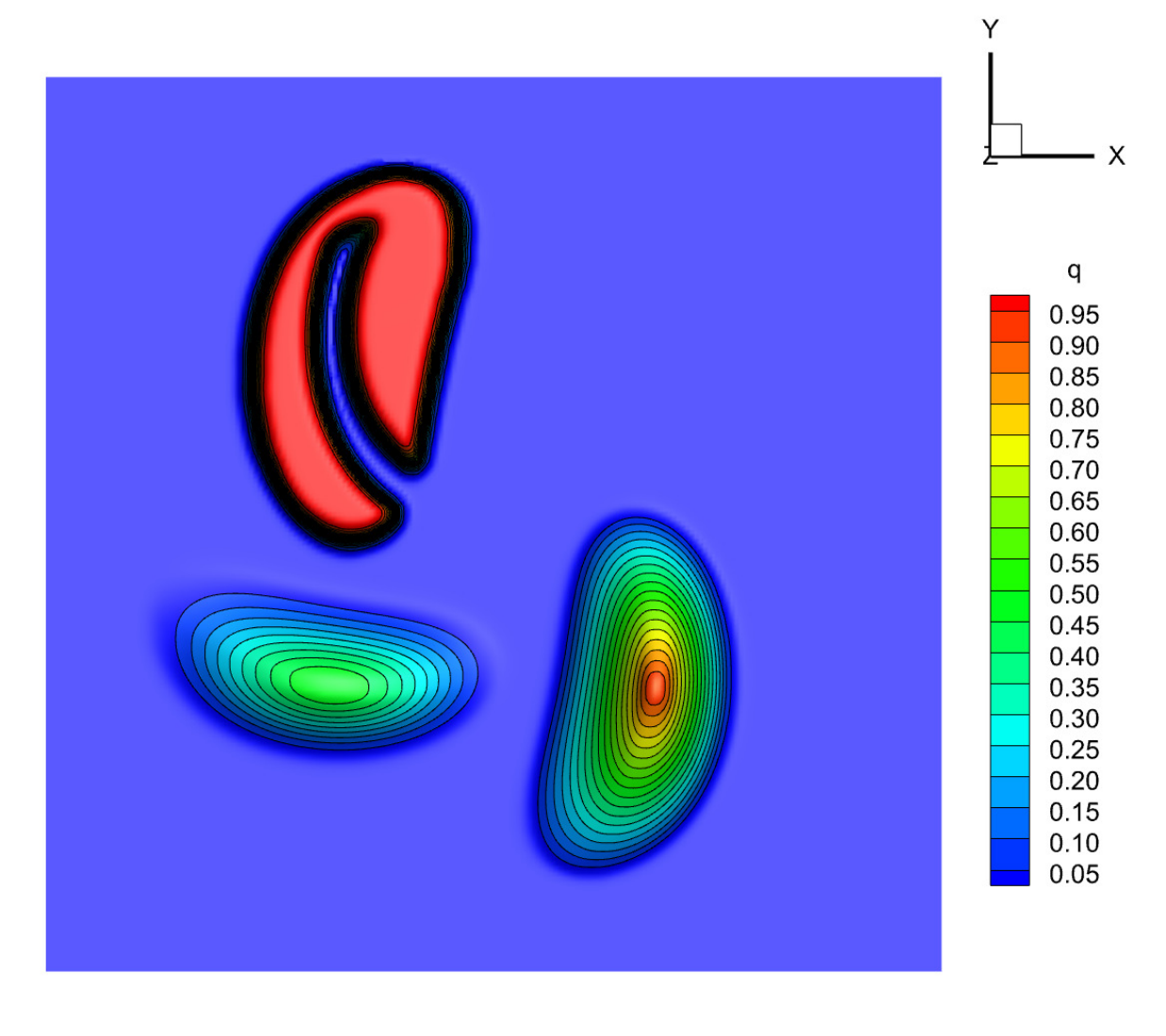} & 
			\includegraphics[width=0.5\textwidth]{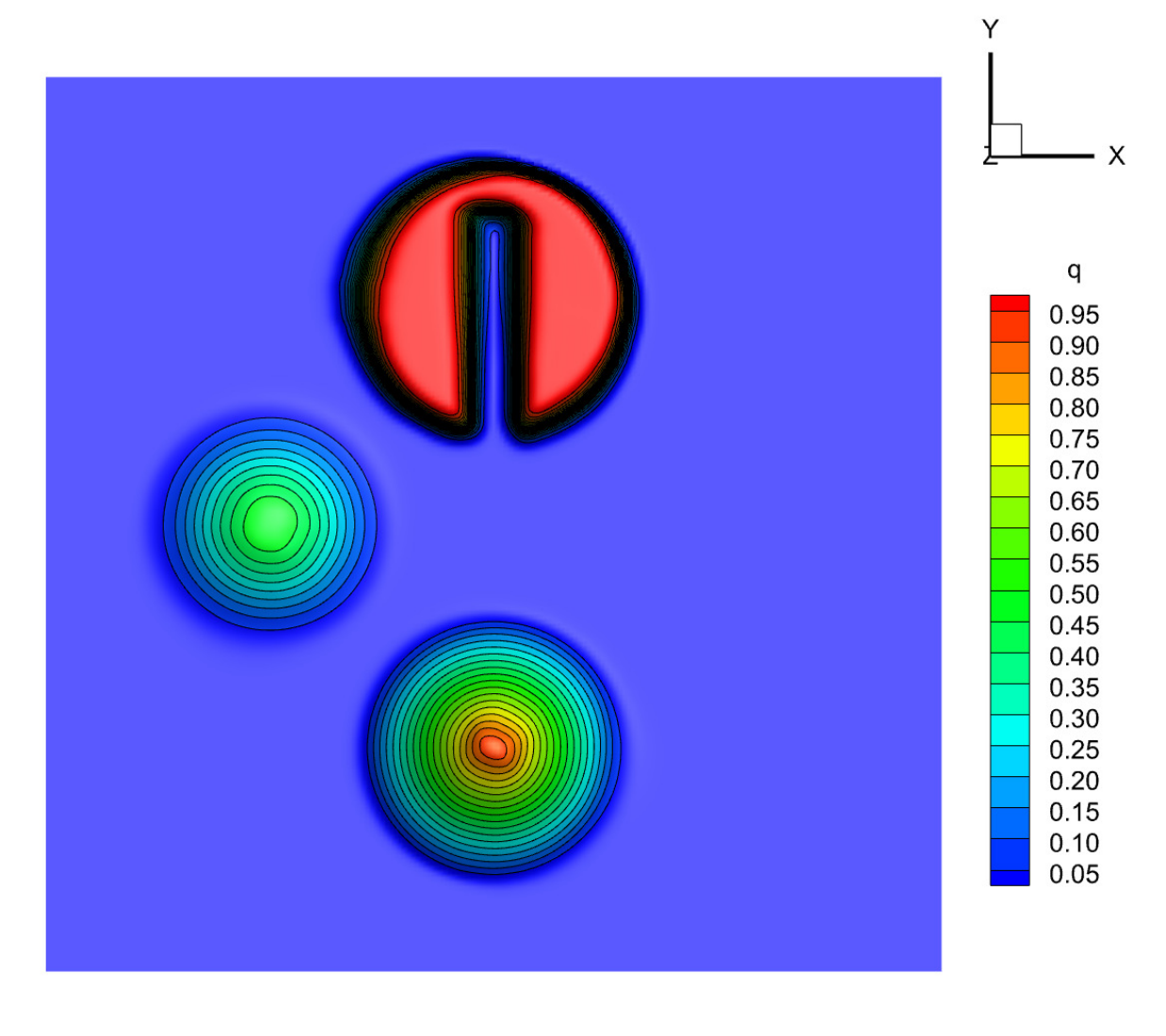}  \\
		\end{tabular} 
		\caption{Swirling deformation on a grid composed of $N_x \times N_y = 200 \times 200$ with $\CFL=10$: numerical solution at time $t=0$, $t=0.5$, $t=1$ and $t=T$ (from top left to bottom right).}
		\label{fig:swirling}
	\end{center}
\end{figure}

This test, proposed in \cite{QuiShu2011}, evaluates the scheme on a linear transport problem with a velocity field that depends on both space and time and that strongly deforms the solution.
We solve
\begin{equation}
	\partial_t q + \nabla\cdot(q\,\u) = 0,\qquad \u(\x,t) = g(t)\,\bm{w}(\x),
\end{equation}
on $\domain=[-\pi,\pi]^2$ on a computational grid of $N_c=200 \times 200$ cells, with
\begin{equation}
	\bm{w}(\x) = \Big(-\cos^2\frac{x}{2}\,\sin y,\;\; \sin x\,\cos^2\frac{y}{2}\Big),\qquad
	g(t) = \pi\cos\Big(\frac{\pi t}{T}\Big),\qquad T = 1.5 .
\end{equation}
The field $\bm{w}(\x)=(\partial_y\psi,-\partial_x\psi)$ is divergence free, with stream function $\psi(x,y)=\frac12(1+\cos x)(1+\cos y)$, and it is tangent to $\partial\Omega$, since $\psi=0$ on the boundary.
The flow swirls the solution around the origin and stretches it into thin filaments up to $t=T/2$, when $g$ vanishes. Then the flow reverses, and the initial profile is recovered exactly at $t=T$.
The initial condition consists of a slotted disk, a cone and a smooth hump, each of radius $r_0=0.3\pi$:
\begin{equation}
	q_0(\x) = \begin{cases}
		1 & \text{if } r_1\le r_0 \text{ and } \big(|x|\ge 0.05\pi \text{ or } y\ge 0.7\pi\big),\\[2pt]
		1-\dfrac{r_2}{r_0} & \text{if } r_2\le r_0,\\[6pt]
		\dfrac14\Big(1+\cos\dfrac{\pi r_3}{r_0}\Big) & \text{if } r_3\le r_0,\\[6pt]
		0 & \text{otherwise},
	\end{cases}
\end{equation}
where $r_1$, $r_2$ and $r_3$ are the distances from the centres $(0,\frac\pi2)$, $(0,-\frac\pi2)$ and $(-\frac\pi2,0)$, respectively.
The slotted disk and the cone are non-smooth, while the hump is $\mathcal{C}^1$.
Within the time step $[t^n,t^{n+1}]$ the velocity is computed by $\bar g^{\,n}\,\bm{w}(\x)$, where $\bar g^{\,n}$ is the time average of $g$:
\begin{equation}
	\bar g^{n} = \frac{1}{\dt^n}\int_{\tn}^{\tnn} g(t)\,\intd t
	= \frac{T}{\dt^n}\Big(\sin\frac{\pi \tnn}{T}-\sin\frac{\pi \tn}{T}\Big),
\end{equation}
so that we recover a steady velocity at each time step, as required in \ref{ssec:feetComputation}.
The time step \eqref{eq:dt2D} is evaluated with the bound $\lambda_{\max}=\max_t|g|\,\max_{\x}|\bm w| = \pi$ with $\CFL=10$, instead of the maximum speed at $\tn$.
This gives a constant time step and it also avoids the very large time steps that \eqref{eq:dt2D} would allow around $t=T/2$, where $g$ vanishes.
Figure \ref{fig:swirling} shows the numerical solution at output times $t=0$, $t=0.5$, $t=1$ and $t=T$. The \SCOUT scheme is capable to preserve extremely well the shape of the solution across the swirling motion, without producing spurious undershoots or overshoots, and maintaining a very sharp profile at discontinuities.

\subsection{Burgers equation with a curved shock}
\label{sec:test2D-shock}
This test assesses the behaviour of the new \SCOUT{} scheme in the presence of a shock. It also exercises the Dirichlet boundary conditions, since the shock enters the domain through its boundary.
We solve the inviscid Burgers equation \eqref{eq:Burgers2D} on $\domain=[-1,1]^2$ which is discretized with $N_c=200 \times 200$ cells.
The flux $\F(q)=(q^2/2,q^2/2)$ and the characteristic velocity $\F'(q)=(q,q)$ are both parallel to the diagonal.
It is therefore convenient to use the rotated coordinates
\begin{equation}
	\xi = \frac{x+y}{\sqrt2},\qquad \eta = \frac{x-y}{\sqrt2},
\end{equation}
in which \eqref{eq:Burgers2D} becomes
\begin{equation}
	\partial_t q + \sqrt2\,\partial_\xi\Big(\frac{q^2}{2}\Big) = 0 .
\end{equation}
No derivative in $\eta$ appears, so each line $\eta=\mathrm{const}$ evolves as an independent one-dimensional Burgers problem in $\xi$.
We take as initial condition, on each line, a Riemann problem whose left state depends on $\eta$:
\begin{equation}
	q_0(\x) = \begin{cases}
		q_L(\eta) & \text{if } \xi < \xi_0,\\
		q_R       & \text{if } \xi \geq \xi_0,
	\end{cases}
	\qquad
	q_L(\eta) = 1 + \frac14\sin(\pi\eta),\quad q_R = \frac14,\quad \xi_0 = -\frac12 .
\end{equation}
Since $q_L(\eta)>q_R$, each Riemann problem develops a single shock, travelling with the Rankine--Hugoniot speed
\begin{equation}
	s(\eta) = \sqrt2\,\frac{q_L(\eta)+q_R}{2},
\end{equation}
and the exact solution reads
\begin{equation}
	q(\x,t) = \begin{cases}
		q_L(\eta) & \text{if } \xi < \xi_0 + s(\eta)\,t,\\
		q_R       & \text{if } \xi > \xi_0 + s(\eta)\,t .
	\end{cases}
\end{equation}
In two space dimensions this is a curved shock front $\xi=\xi_s(\eta,t)=\xi_0+s(\eta)\,t$ that bends as it moves, since its speed varies along the front between $s_{\min}=\sqrt2/2$ and $s_{\max}=3\sqrt2/4$.
It is an exact weak solution of \eqref{eq:Burgers2D}.
For a normal $\n\propto(1,-\partial_\eta\xi_s)$ to the front in the $(\xi,\eta)$ coordinates, the jump of the flux $[\F]\cdot\n=\sqrt2\,[q^2/2]$ only involves the $\xi$ component.
The Rankine--Hugoniot condition across the curved front therefore reduces to the one-dimensional one, $\partial_t\xi_s\,[q]=\sqrt2\,[q^2/2]$.
The Lax entropy condition $\sqrt2\,q_L>s>\sqrt2\,q_R$ holds everywhere, so the characteristics run into the shock from both sides.
The final time is $T=0.5$. The time-dependent exact solution is prescribed outside $\domain$.
The left state $q_L(\eta)$, which varies along the boundary, enters the domain through the left and bottom sides, and the shock intersects the boundary of the domain during the whole simulation. To stabilize the scheme, we use artificial viscosity with coefficients $\cdiff=\{1e-02, \,5e-03, \,2.5e-03 \}$.

\begin{figure}[!htbp]
	\begin{center}
		\begin{tabular}{cc} 
			\includegraphics[width=0.5\textwidth]{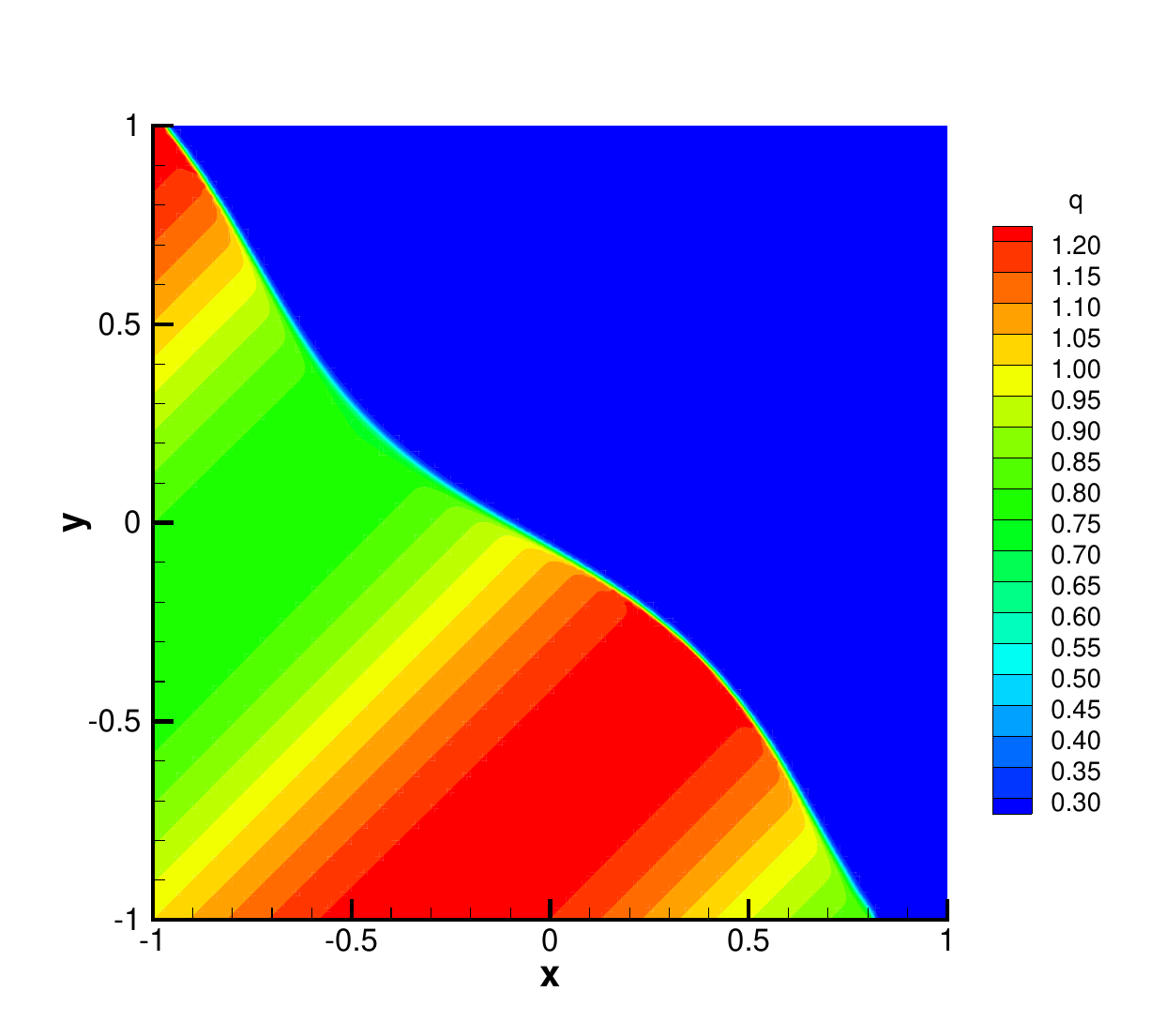} & 
			\includegraphics[width=0.5\textwidth]{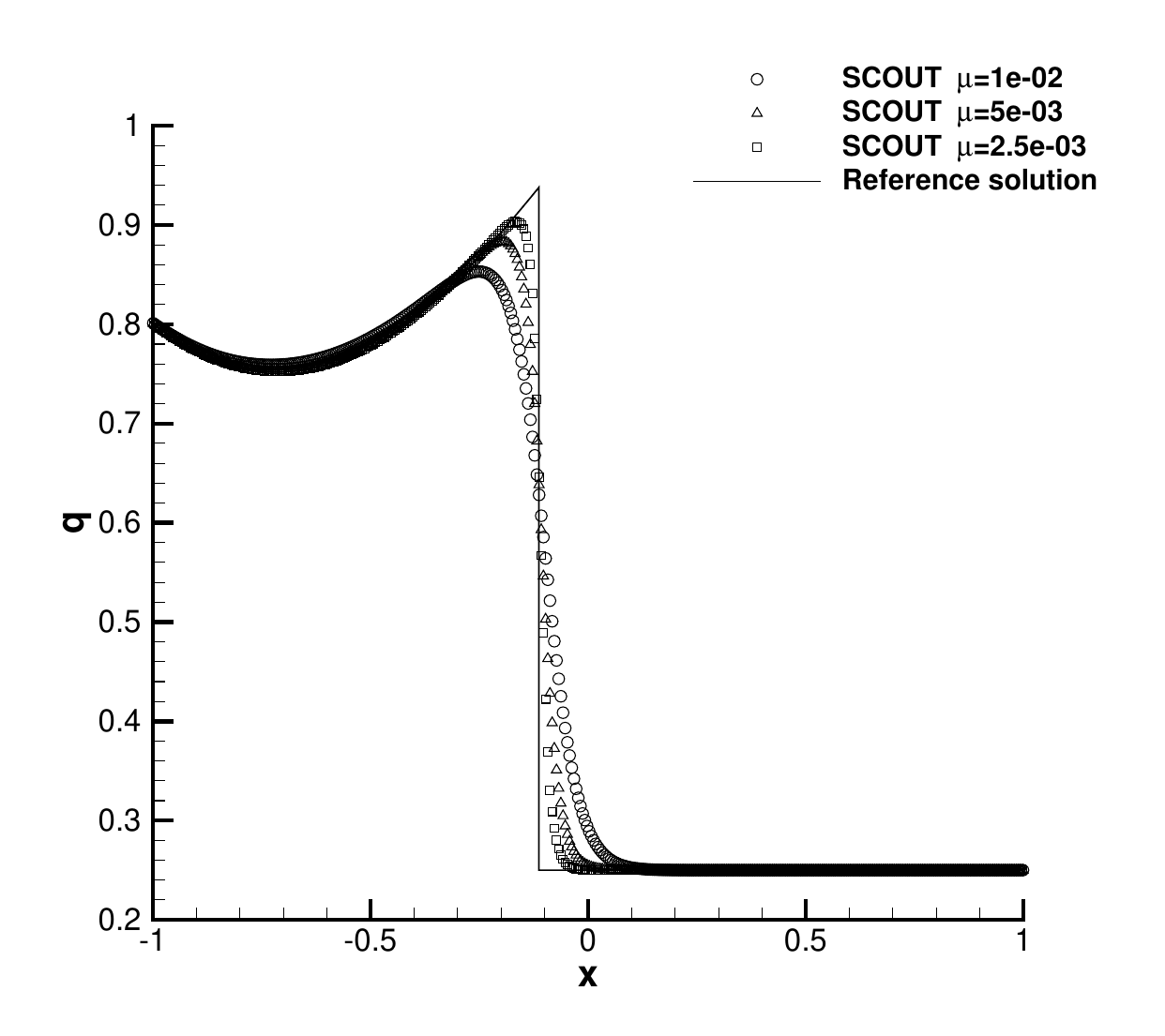}  \\
			\includegraphics[width=0.5\textwidth]{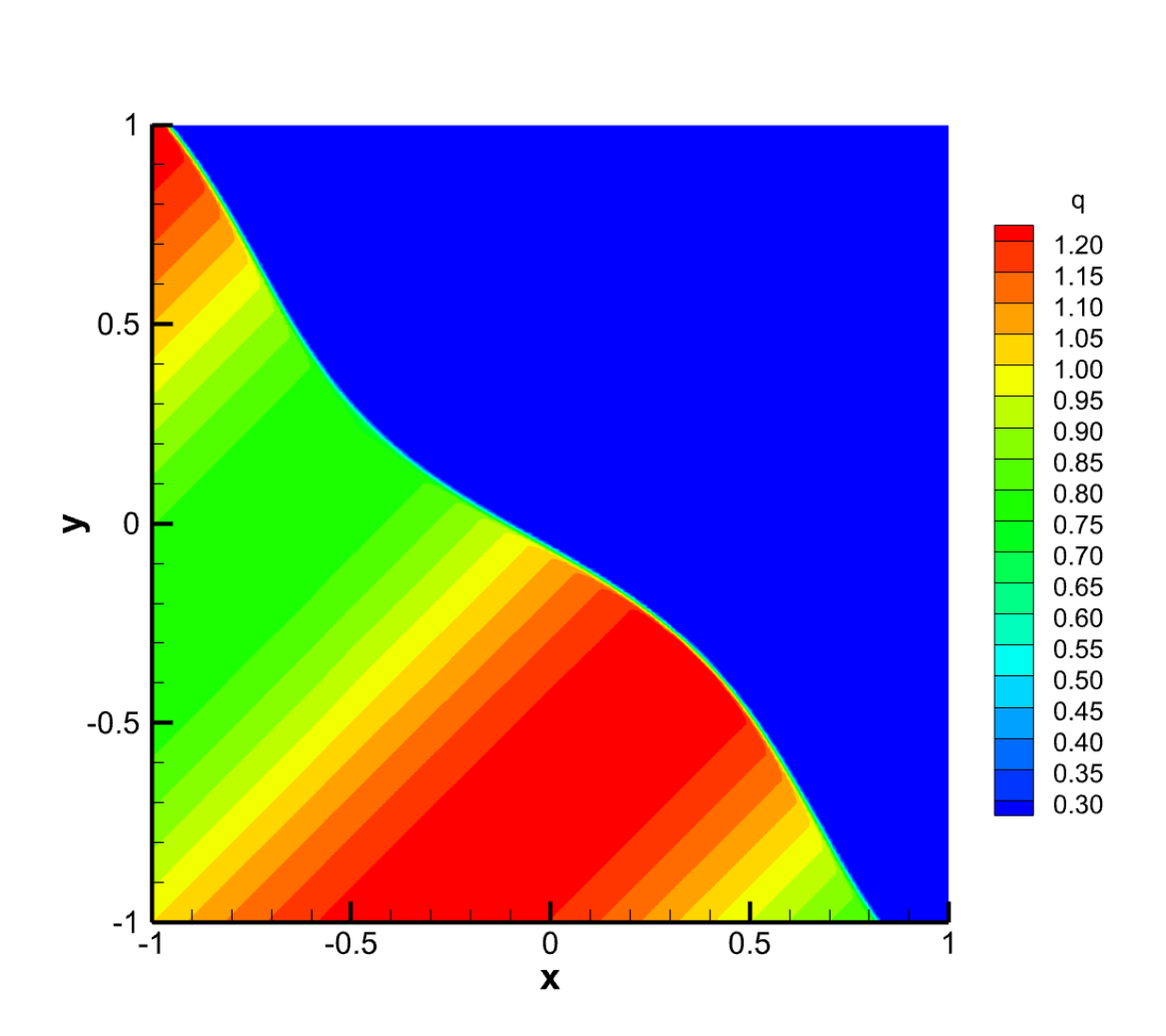} & 
			\includegraphics[width=0.5\textwidth]{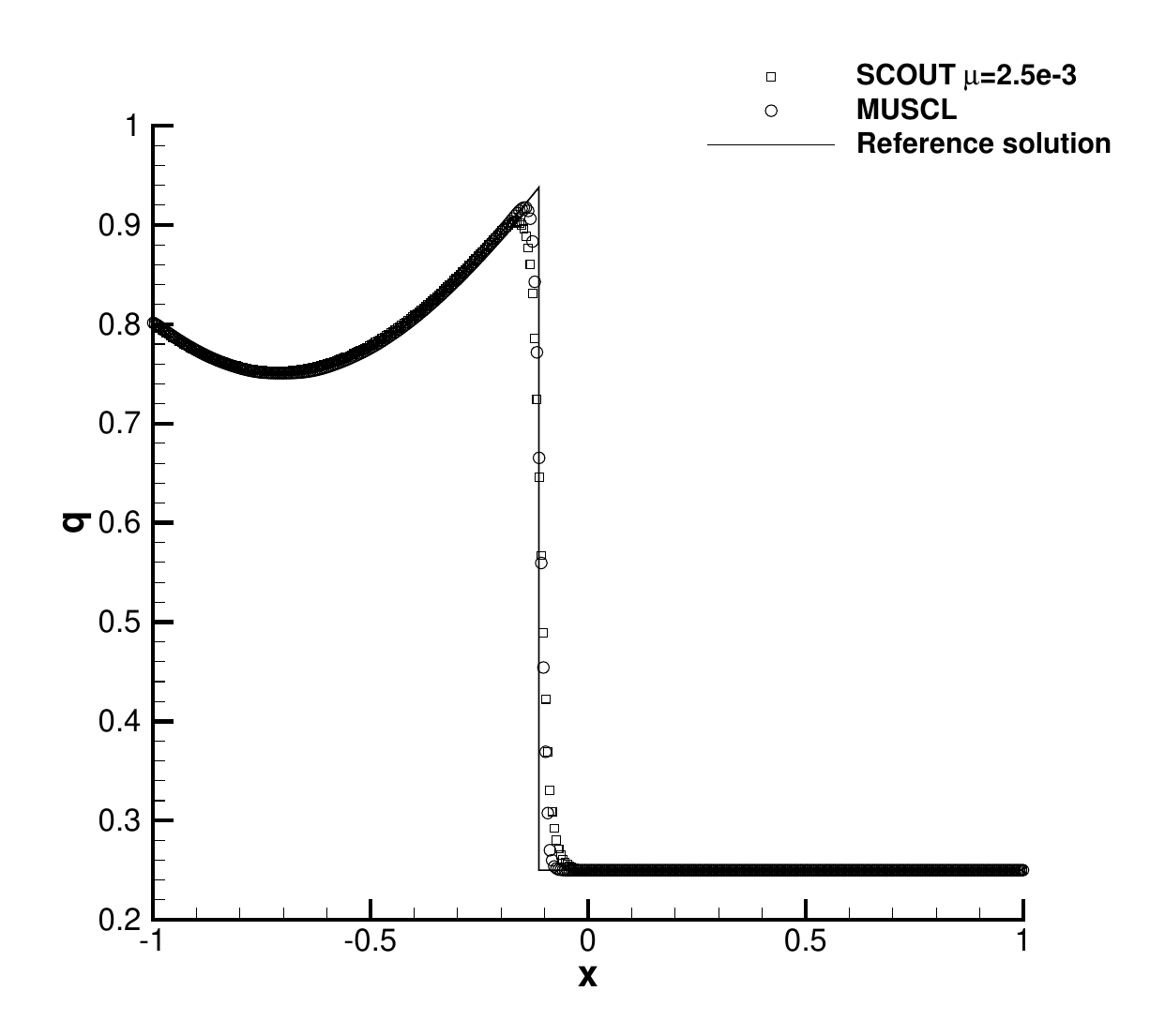}  \\
		\end{tabular} 
		\caption{Burgers shock on a grid of $N_x \times N_y = 200 \times 200$ with $\CFL=10$ at $t=T$. Top row: numerical solution with artificial viscosity $\cdiff=2.5e-03$ (left) and comparison against the reference solution with three different values of artificial viscosity (right). Bottom row: numerical solution with MUSCL scheme (left) and comparison against the SCOUT scheme. (right).}
		\label{fig:Burgers_shock}
	\end{center}
\end{figure}

The same test case is also run on the same mesh with a standard explicit second order MUSCL scheme. The results are shown in Figure~\ref{fig:Burgers_shock}: \SCOUT{} captures the shock at the correct position, and the shock becomes sharper as the artificial viscosity coefficient is reduced, as expected.
The computational times of \SCOUT{} and the MUSCL scheme are compared in Table \ref{tab:cpu} for three different mesh sizes. \SCOUT{} is about 1.2-1.4 times faster than the MUSCL scheme.

\begin{table}[!h]
	\centering
	\begin{tabular}{c|c|c|c}
		$N_x$ & $\SCOUT$ & MUSCL & ratio MUSCL/$\SCOUT$ \\  \hline
		$100$ & $2.31$   & $2.86$   & $1.24$ \\ 
		$200$ & $16.97$  & $24.45$  & $1.44$ \\ 
		$400$ & $193.11$ & $239.55$ & $1.24$ 
	\end{tabular}
	\caption{Burgers shock. Computational times (in seconds) of the $\SCOUT$ scheme with $\CFL=10$ and of the MUSCL scheme on a grid composed of $N_c=200 \times 200$ cells. The ratio of computational times is also reported.}
	\label{tab:cpu}
\end{table}

\section{Conclusions}\label{sec:concl}
In this work, we have designed, implemented, and validated the two-dimensional $\SCOUT$ method for advection-diffusion problems on uniform Cartesian grids. The new finite volume scheme arises from a conservative semi-Lagrangian discretization of both advection and diffusion contributions that achieves second-order of accuracy in space and time, while also being unconditionally stable. Moreover, the scheme is written in flux form, so that mass conservation in ensured by construction.

To compute the numerical fluxes, the governing PDE is integrated over a space-time domain defined by a cell face and by its associated characteristic surface: application of Gauss theorem eventually enables to compute the time integrals of the flux using only spatial information at the beginning of the time step. 
In the linear case, the backward tracking of the face is carried out by means of a high-order Taylor expansion of the trajectories associated to the two extrema of the face, while in the nonlinear case a Newton method is employed to approximate the feet of the two extrema, and of the face midpoint. In both cases, Gauss theorem requires to compute the integral of the solution known at the previous time level over the projection of the Lagrangian surface emanating from each face of the computational mesh. This is achieved via a suitable partitioning of the domain and an exact integration of the cellwise linear reconstruction operator of the numerical solution. In addition, the nonlinear case needs the computation of an integral along the characteristic surface that can be again computed explicitly, by exploiting the characteristics. 

Diffusion is also incorporated within the conservative semi-Lagrangian framework, as for the one-dimensional case, leading to a multidimensional characteristic-based Crank-Nicolson time-marching scheme, that preserves second-order of accuracy and unconditional stability. This would not be the case if a classical Crank-Nicolson method, not based on the semi-Lagrangian formulation nor coupled with the advection, was adopted. 

A wide range of linear and nonlinear advection and advection-diffusion test cases are presented to assess the accuracy, performance and stability of the proposed scheme. When the exact solution is known, we show that second order of accuracy is achieved. Other comparisons with the literature or standard explicit schemes are proposed to demonstrate the robustness and the efficiency of the $\SCOUT$ scheme. To the best of our knowledge, for the first time simulations have been run with CFL numbers up to 10 with fully conservative semi-Lagrangian methods.  

Future developments include extending the proposed numerical method to unstructured meshes and to nonlinear systems of conservation laws, such as the Euler-Fourier model. We also plan to investigate higher-order space-time conservative semi-Lagrangian schemes based on the $\SCOUT$ framework, and the recent developments with discontinuous Galerkin schemes proposed in \cite{tavelli2024new}.

\section*{Acknowledgments}
The author is grateful to the \href{https://shark-fv.eu/home-shark/}{SHARK-FV 2026 workshop}, where the main ideas of this paper were first conceived through fruitful scientific discussions with Walter Boscheri, Matteo Semplice and Maurizio Tavelli.
The author is member of the GNCS-INdAM (\textit{Istituto Nazionale di Alta Matematica}) group.

\section*{Declarations}

\paragraph{Conflicts of interest.} The author declares no conflict of interest.

\paragraph{Availability of data and material.} Data and material are available upon reasonable request addressed to the corresponding author.

\paragraph{Code availability.} The code is written in \texttt{Fortran} programming language and is available upon reasonable request addressed to the corresponding author.

\paragraph{Ethics approval.} Not applicable.

\paragraph{Consent to participate.} Not applicable.

\paragraph{Consent for publication.} Not applicable.

\section*{Data availability}
The datasets generated during the current study are available from the corresponding author upon reasonable request.

\bibliographystyle{plain}
\bibliography{biblio.bib}   %

\end{document}